\documentclass[11pt]{article}
\usepackage[utf8]{inputenc}
\usepackage[T1]{fontenc}
\usepackage[english]{babel}
\usepackage[a4paper,margin=1in]{geometry}
\usepackage{graphicx}
\usepackage{subfigure}
\usepackage{multirow}
\usepackage{amsfonts}
\usepackage{amsmath}
\usepackage{bm}
\usepackage{comment}
\usepackage{times}
\usepackage{algorithm}
\usepackage{algpseudocode}
\usepackage{setspace}
\usepackage{tcolorbox} 
\usepackage[normalem]{ulem} 
\usepackage{amssymb,amsthm} 
\usepackage{rotating} 
\usepackage{enumerate} 
\usepackage[dvips]{epsfig} 
\usepackage{multicol} 
\usepackage{url} 
\usepackage{color} 
\usepackage{xfrac} 
\usepackage{float}  
\usepackage{hyperref} 
\hypersetup{hidelinks}
\usepackage{orcidlink}
\usepackage{booktabs,caption}
\usepackage[section]{placeins}
\newtheorem{teo}{Theorem}
\newtheorem{prop}[teo]{Proposition}
\newtheorem{lem}[teo]{Lemma}
\newtheorem{cor}[teo]{Corollary}
\newcommand{\R}{\mathbb{R}}
\newcommand{\erfc}{\operatorname{erfc}}
\newcommand{\eps}{\varepsilon}
\newcommand{\Lnu}{L_\nu}

\usepackage{authblk}

\title{Admissible Singular Enrichment for\\ Physics-Informed Neural Networks}
\author[1]{André J. P. de Oliveira\,\orcidlink{0000-0003-4566-5586}\thanks{Corresponding author: \texttt{andre.pereira@ifnmg.edu.br}}}
\affil[1]{Federal Institute of Northern Minas Gerais, IFNMG, Campus Porteirinha, Avenida José Silveira Lopes, nº 429 Vila Serranópolis, Porteirinha - MG, 39520-000, Brazil.}
\date{}

\begin{document}
\maketitle

\begin{abstract}
\noindent Incompatible data at a vertex can produce singularities that impair approximation by physics-informed neural networks. We show that an approximation enriched with a singular function can satisfy the data exactly and have infinite continuous loss, even with zero loss on a finite interior sample. We establish an admissibility criterion for homogeneous enrichments based on square integrability of the strong residual. For a reaction--diffusion equation, we construct a corner expansion of arbitrary order and characterize the regularity of the network target as a function of the number of terms incorporated. We obtain optimal rates for the infimum of the loss without enrichment under a time derivative constraint and a constructive bound with enrichment. At the first time evaluated, enrichments that include reaction correctors yield a median error in the corner layer more than three orders of magnitude lower than that obtained with the trainable similarity profile. In the Stokes cavity, at the largest training budget, Taylor enrichment reduces the median velocity error from $44\%$ to $1.6\%$ with a discontinuous lid and increases it with a smooth lid.
\newline 

\end{abstract}

\newpage
\section*{Highlights}
\begin{itemize}
	\item A singularly enriched approximation can satisfy incompatible data exactly and still have infinite continuous loss.
	\item An admissibility criterion for homogeneous enrichments is based on square integrability of the strong residual.
	\item A corner expansion of arbitrary order is constructed for a reaction--diffusion equation with incompatible data.
	\item In the Stokes cavity, the effect of Taylor enrichment depends on the compatibility of the data left to the network.
\end{itemize}

\newpage

\section{Introduction}
\setstretch{1.15}

An approximation can satisfy the data of a differential equation exactly and have a residual of infinite norm. This possibility is particularly relevant to physics-informed neural networks (PINNs)~\cite{raissi2019}, whose training minimizes a sample-based approximation of the integral of the squared residual plus data penalties. Convergence analyses of this method rely on solution regularity assumptions~\cite{shin2020,mishra2023} that incompatible data at a vertex may compromise.

In a parabolic equation, initial and boundary conditions with different values at the corner where the boundary meets the initial time violate, already at order zero, a compatibility condition necessary for regularity up to the initial time~\cite{temam1982,chen2011}. In the lid-driven cavity, the velocity jumps from one to zero at the upper corners, and the vorticity diverges as the inverse of the distance to the corner~\cite{taylor1962,stortkuhl1994}. In both problems, the solution has derivatives that are not square integrable, although its strong residual vanishes. We examine how the choice of enrichment affects the integrability of the residual of the approximation.

The lid-driven cavity is used to evaluate PINNs for incompressible flows~\cite{wang2023expert,hao2023pinnacle}. In the parabolic setting, incompatibilities between initial and boundary data have been studied for the heat equation~\cite{flyer2003} and for reaction--diffusion equations~\cite{chen2011,gracia2019}. In both problems, the leading term of the corner expansion has an explicit expression~\cite{flyer2003,taylor1962}, allowing it to be incorporated into the approximation before training.

Enrichment with singular functions has precedents in finite elements~\cite{strang1973,fix1973}, including the representation of crack tips by the extended finite element method~\cite{moes1999}. A related strategy consists in subtracting the singular component before discretization~\cite{flyer2003,chen2011}. Boyd and Flyer~\cite{boyd1999} relate data compatibility to the rate of spectral convergence. Initial transient correctors are used for the heat equation~\cite{flyer2003}, Burgers' equation and nonlinear reaction--diffusion~\cite{chen2011}, and Gracia and O'Riordan~\cite{gracia2019} combine singularity subtraction with layer-adapted meshes for singularly perturbed parabolic problems. In the cavity, Chebyshev methods incorporate subtraction of the Stokes singularity~\cite{schultz1989}, and Botella and Peyret~\cite{botella1998} subtract the leading terms of the corner expansion.

In PINNs, exact enforcement of boundary conditions by construction is an established technique~\cite{lagaris1998,sukumar2022}. An approximation continuous at the vertex, however, cannot simultaneously reproduce traces that prescribe distinct limits for the same quantity. In the cavity, strategies include adopting a continuous lid velocity that vanishes at the corners~\cite{hao2023pinnacle} and locally reducing the loss weights near the corners~\cite{sheikholeslami2025}. Even with a smoothed lid, Roohi and McDevitt~\cite{roohi2026} observe a concentration of error at the upper corners of deep cavities. Liu and Yang~\cite{liu2022vpv} reduce the regularity requirements with a first-order least-squares formulation in velocity, pressure and vorticity.

The analytical structure of the solution can also guide the construction of the approximation itself. Hu, Jin and Zhou use singular corner functions in PINNs for Poisson problems~\cite{hu2024sepinn} and separate source singularities in a variational formulation~\cite{hu2023split}. Gu and coauthors~\cite{gu2022} incorporate asymptotic crack-tip fields. Gie and coauthors construct boundary layer correctors~\cite{gie2023} and corner layer correctors in convex polygons~\cite{giecorner2026}. Other approaches use separate networks for the inner and outer expansions~\cite{arzani2023} or activation functions inspired by analytical solutions~\cite{abbasi2022}.

Incorporating a singular function raises an additional question: what conditions must this function satisfy to reproduce incompatible data without making the continuous loss of a PINN infinite? We show that enrichments with the same local traces can differ in the integrability of the strong residual.

We answer this question in three steps. First, we establish a local admissibility criterion for homogeneous enrichments. When the lower-order terms are square integrable, admissibility depends on the degree of homogeneity of the enrichment, the order of the operator and the homogeneous dimension of the domain, with an exception for elements of the kernel of the operator. Second, for a reaction--diffusion equation with incompatible data, we construct a corner expansion of arbitrary order and characterize the regularity of the network target. Without enrichment, we obtain optimal rates for the infimum of the loss over the class of smooth approximations with bounded time derivative. With enrichment, we establish a constructive bound on the loss. We also exhibit inadmissible enrichments for which, given any finite interior sample, there exists a smooth correction that makes the sampled loss vanish. Third, we show that in the Stokes cavity, compatibility of the traces of the remainder and admissibility of the enrichment are independent conditions. An enrichment can reproduce the local corner data and have a biharmonic residual of infinite norm, and Taylor enrichment remains biharmonic when a change in lid velocity makes the traces of the remainder incompatible.

The numerical experiments assess the effect of the number of enrichment terms on global and local errors, compare admissible and inadmissible enrichments and examine how lid velocity changes the effect of Taylor enrichment.

The rest of the paper is organized as follows. Section~\ref{sec:adm} presents the admissibility criterion. Sections~\ref{sec:canto} and~\ref{sec:cav} address the space--time corner and the Stokes cavity, respectively. Sections~\ref{sec:exp}, \ref{sec:disc} and~\ref{sec:concl} present the experiments, discussion and conclusions. Appendix~\ref{ap:obst} proves the optimal rates without enrichment, Appendix~\ref{ap:serie} collects the proofs concerning the corner expansion, the network target and the constructive bound, and Appendix~\ref{ap:estab} establishes the stability estimate.

\section{Admissibility}\label{sec:adm}
When two enrichments reproduce the same data, the integrability of the interior residual can distinguish them. To establish this distinction, we consider separately the residual of the incorporated function and the effect of the trainable correction.
Let $u$ be a solution of $Lu=F(u)$ in $\Omega$, with $\mathcal Bu=b$ on the boundary faces with prescribed data, where $L$ is a linear differential operator of order $p$, measured according to the dilation under consideration, $\mathcal B$ collects the trace operators and $F$ contains the lower-order terms. We define
\begin{equation}\label{eq:J}
J(v)=\|Lv-F(v)\|_{L^2(\Omega)}^2+\lambda\,\|\mathcal Bv-b\|_{Y}^2,\qquad\lambda>0,
\end{equation}
where $Y$ is the product of the $L^2$ spaces of the faces with prescribed data. We set $J(v)=+\infty$ when any term is not finite. PINN training uses a sampled version of $J$. We consider approximations of the form $v=S+h$, where $S$ is a fixed singular function and $h$ is a trained correction, smooth up to the boundary. We say that $S$ is \emph{admissible} when $LS-F(S)\in L^2(\Omega)$.

To characterize admissibility near the vertex, we consider functions homogeneous under the natural dilations of the two problems: $\delta_\rho(x,t)=(\rho x,\rho^2t)$ in the parabolic case and $\delta_\rho x=\rho x$ in the planar elliptic case. Let $Q$ be defined by $|\det D\delta_\rho|=\rho^Q$ ($Q=3$ and $Q=2$, respectively) and let $r$ be a continuous function, positive away from the origin, with $r(\delta_\rho z)=\rho\,r(z)$. A function $\sigma$ is homogeneous of degree $\gamma$ if $\sigma(\delta_\rho z)=\rho^\gamma \sigma(z)$, and $L$ is homogeneous of order $p$ if $L(v\circ\delta_\rho)=\rho^p(Lv)\circ\delta_\rho$.

\begin{lem}[local integrability of homogeneous functions]\label{lem:hom}
Let $K$ be an open set with $0\in\partial K$ and $\delta_\rho K=K$ for every $\rho>0$. Let $L$ be homogeneous of order $p$ and $\sigma$ homogeneous of degree $\gamma\in\mathbb C$, with $L\sigma$ represented by a measurable function on $K$ and belonging to $L^2(K\cap\{1/2\le r<1\})$. Then $L\sigma\in L^2(K\cap\{r<1\})$ if and only if $L\sigma=0$ in $K$ or $\operatorname{Re}\gamma>p-Q/2$.
\end{lem}
\begin{proof}
If $L\sigma=0$ almost everywhere in $K$, the conclusion is immediate. Otherwise, let $A=K\cap\{1/2\le r<1\}$. By homogeneity, $0<\|L\sigma\|_{L^2(A)}<\infty$. Since $L\sigma$ is homogeneous of degree $\gamma-p$, the change of variables $z=\delta_{2^{-j}}y$ gives
\[
\int_{K\cap\{r<1\}}|L\sigma|^2\,dz=\|L\sigma\|_{L^2(A)}^2\sum_{j=0}^\infty2^{-j(2\operatorname{Re}\gamma -2p+Q)} .
\]
If $L\sigma\not\equiv0$, the series converges precisely when $\operatorname{Re}\gamma>p-Q/2$. At equality, the divergence is logarithmic.
\end{proof}

If $F(S)\in L^2$, Lemma~\ref{lem:hom} characterizes local admissibility of a homogeneous component near the vertex: it lies in the kernel of $L$ or has degree above the threshold. In both problems in this paper, the leading singular function lies below the threshold and is admissible only because it belongs to the kernel (Table~\ref{tab:limiar}).

\begin{table}[!htb]\centering\small
\caption{Integrability threshold $\operatorname{Re}\gamma>p-Q/2$ for homogeneous components outside the kernel of the operator, and degrees of the corner components.}\label{tab:limiar}
\resizebox{\linewidth}{!}{\begin{tabular}{llll}
\toprule
Problem & Threshold & Leading component in the kernel of $L$ & Possible subsequent component\\
\midrule
Space--time corner ($p=2$, $Q=3$) & $\gamma>1/2$ & heat corrector in Eq.~\eqref{eq:E}, $\gamma=0$ & first reaction corrector, $\gamma=2$\\
Streamfunction cavity formulation ($p=4$, $Q=2$) & $\operatorname{Re}\gamma>3$ & Taylor solution, $\gamma=1$ & Moffatt mode~\cite{moffatt1964}, $\operatorname{Re}\gamma\approx3.74$\\
\bottomrule
\end{tabular}}
\end{table}

Admissibility concerns the fixed singular function. To analyze the approximation, we also consider the class $\mathcal A\subset C^\infty(\overline\Omega)$ of corrections $h$ allowed by the constraints of the ansatz. We distinguish four situations. I and II concern the interior residual, and III and P concern the treatment of incompatible traces.

\emph{I. Admissibility and approximation.} If $S$ is admissible and $u-S$ belongs to the closure of $\mathcal A$ in a topology in which $h\mapsto J(S+h)$ is continuous at $u-S$, then $\inf_{h\in\mathcal A}J(S+h)=0$.

\emph{II. Persistence of the singularity.} If $LS-F(S)\notin L^2(\Omega)$ and $Lh-[F(S+h)-F(S)]\in L^2(\Omega)$ for every $h\in\mathcal A$, then $J(S+h)=+\infty$ for every $h\in\mathcal A$, by linearity of $L$.

\emph{III. Hard incompatibility.} For $S=0$, exact enforcement of traces requiring distinct limits at the vertex for the same continuous quantity ($u$ at the space--time corner and $\nabla\psi$ in the cavity) makes $\mathcal A$ empty.

\emph{P. Penalization.} For $S=0$, penalizing at least one of the incompatible traces allows nonempty smooth classes. In the parabolic problem, Theorem~\ref{teo:obst} quantifies how much the loss can decrease when the time derivative of the approximation is bounded.

\section{Space--time corner}\label{sec:canto}
In the parabolic problem, data incompatibility generates an initial layer whose spatial scale is determined by diffusion. The analysis begins by identifying the singular component responsible for the loss of regularity.

\subsection{Problem and regularity}

The model problem, in $Q_T=(0,1)\times(0,T)$ and with $\nu,k,T>0$, is
\begin{equation}\label{eq:rd}
u_t=\nu u_{xx}+f(u),\quad f(u)=k\,u(1-u),\qquad u(x,0)=0,\quad u(0,t)=1,\quad u(1,t)=0 .
\end{equation}
We consider the bounded solution, classical for $t>0$. The zeroth-order compatibility condition~\cite{temam1982,chen2011} is violated at the vertex $(0,0)$, and the incompatibility is handled by the classical heat equation corrector~\cite{flyer2003,chen2011},
\begin{equation}\label{eq:E}
E(x,t)=\erfc\!\Big(\frac{x}{2\sqrt{\nu t}}\Big),\qquad \erfc(z)=\frac2{\sqrt\pi}\int_z^\infty e^{-s^2}\,ds .
\end{equation}
Let $\eta=x/\sqrt{\nu t}$, $\Lnu=\partial_t-\nu\partial_{xx}$ and let $\chi\in C^\infty([0,1])$ be a cutoff function equal to one near $x=0$ and zero near $x=1$.

\begin{teo}[regularity after subtraction of the heat corrector]\label{teo:reg}
Let $u$ be the bounded solution of Eq.~\eqref{eq:rd}, $E$ the corrector in Eq.~\eqref{eq:E} and $\chi$ the cutoff above. For every $t>0$, $\int_0^\infty E_t(x,t)^2\,dx=\dfrac{\sqrt\nu}{4\sqrt{2\pi}}\,t^{-3/2}$. Moreover, $u_t,u_{xx}\notin L^2(Q_T)$, whereas $w_1=u-\chi E$ satisfies $\partial_tw_1,\partial_{xx}w_1\in L^2(Q_T)$.
\end{teo}
\begin{proof}
$E_t=\frac{x}{2\sqrt{\pi\nu}}t^{-3/2}e^{-x^2/(4\nu t)}$ and $\int_0^\infty x^2e^{-x^2/(2\nu t)}dx=\sqrt{\pi/2}\,(\nu t)^{3/2}$ give the identity (the part of the integral outside $(0,1)$ is exponentially small). Since $\Lnu E=0$ and $\int_0^Tt^{-3/2}dt=\infty$, it follows that $\partial_t(\chi E),\partial_{xx}(\chi E)\notin L^2(Q_T)$. The function $w_1$ has zero data and $\Lnu w_1=f(u)+\nu\chi''E+2\nu\chi'E_x$. Since $0\le u\le1$ and the derivatives of $\chi$ are supported away from the corner, the right-hand side belongs to $L^2$, and maximal $L^2$ regularity of the Dirichlet heat operator~\cite{desimon1964} gives $\partial_tw_1,\partial_{xx}w_1\in L^2(Q_T)$. The conclusion for $u=\chi E+w_1$ follows.
\end{proof}

\subsection{Corner expansion}

Subtracting the heat corrector restores square integrability of the principal derivatives. To determine the regularity of the network target, we examine the similarity terms generated by the reaction.

\begin{teo}[corner expansion]\label{teo:serie}
For each integer $m\ge1$, as $t\downarrow0$,
\begin{equation}\label{eq:serie}
u(x,t)=\sum_{j=0}^{m-1}t^{\,j}\,W_j(\eta)+e_m(x,t),\qquad W_0(\eta)=\erfc(\eta/2),\qquad\|e_m(\cdot,t)\|_\infty\le C_mt^m,
\end{equation}
where, for $n\ge1$, $W_n\in C^2([0,\infty))$ is the unique solution of
\begin{equation}\label{eq:edo}
n\,W_n-\frac{\eta}{2}\,W_n'-W_n''=H_n:=k\Big(W_{n-1}-\sum_{a+b=n-1}W_aW_b\Big),\qquad W_n(0)=0,\quad\lim_{\eta\to\infty}W_n(\eta)=0 ,
\end{equation}
with the sum taken over $a,b\ge0$.
For each $x_0\in(0,1)$ and integers $i,j\ge0$, there exist $C,c,t_0>0$, depending on $i,j,m,x_0,\nu$ and $k$, such that
\begin{equation}\label{eq:derivadas}
|\partial_x^i\partial_t^je_m(x,t)|\le C\,t^{\,m-i/2-j}\,e^{-c\,x^2/(\nu t)},\qquad 0\le x\le x_0,\quad0<t<t_0 .
\end{equation}
Moreover, $W_1(\eta)>0$ for $\eta>0$ and $W_1'(0)>0$.
\end{teo}
\noindent The proof is in Appendix~\ref{ap:serie}. We call $W_j$ the similarity profiles and $t^jW_j(\eta)$ the terms of the expansion. The leading term, $E=W_0(\eta)$, is the heat corrector, and $t\,W_1(\eta)$ is the first reaction corrector. We write $S_m=\chi\sum_{j<m}t^jW_j$ for the enrichment with $m$ terms and $w_m=u-S_m$ for the remainder. Each term $t^jW_j(\eta)$ is homogeneous of degree $2j$. Only the leading profile lies below the threshold in Table~\ref{tab:limiar}, and its admissibility follows from $\Lnu E=0$.

\subsection{Output layer and network target}

\begin{figure}[!htb]\centering
\makebox[\textwidth][c]{\includegraphics[width=\textwidth]{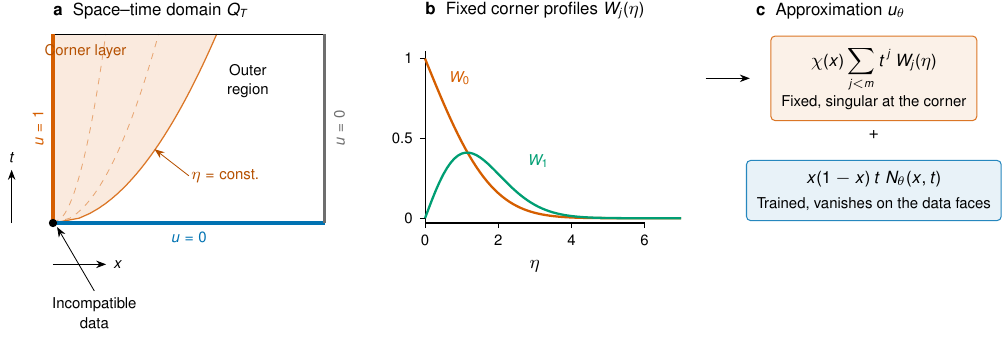}}
\caption{Construction of the enriched approximation. (a) Domain $Q_T$ and prescribed data. The shaded region represents the parabolic layer, and the dashed curves represent constant values of $\eta$. (b) Similarity profiles $W_0$ and $W_1$, computed before training. (c) Sum of the fixed enrichment and the trainable correction in the output layer, Eq.~\eqref{eq:ansatz}.}\label{fig:rede}
\end{figure}

We incorporate the profiles responsible for the corner singularity into the output layer and, to preserve the data on the open faces, multiply the trainable component by a factor that vanishes on these faces:
\begin{equation}\label{eq:ansatz}
u_\theta(x,t)=\chi(x)\sum_{j=0}^{m-1}t^{\,j}\,W_j\!\Big(\frac{x}{\sqrt{\nu t}}\Big)+x(1-x)\,t\,N_\theta(x,t),
\end{equation}
where $N_\theta$ is a fully connected network with inputs $(x,t)$ (Figure~\ref{fig:rede}). The initial and lateral conditions in Eq.~\eqref{eq:rd} are satisfied exactly on the open faces for every $\theta$, and the loss reduces to the squared norm of the interior residual.

\begin{cor}[network target]\label{cor:alvo}
Under the hypotheses of Theorem~\ref{teo:serie}, let $m\ge1$ be an integer. The network target, $N_m^\star=w_m/[x(1-x)\,t]$, satisfies, as $t\downarrow0$ and uniformly for $\eta$ in compact subsets of $(0,\infty)$,
\begin{equation}\label{eq:alvo}
N_m^\star=\frac{t^{\,m-3/2}}{\sqrt\nu}\Big[\frac{W_m(\eta)}{\eta}+O(\sqrt t)\Big].
\end{equation}
For $m=1$, $N_m^\star\in L^2(Q_T)$ and it is unbounded like $t^{-1/2}$ along each similarity ray with $\eta>0$. For $m=2$ and $m=3$, the extension by zero at $t=0$ belongs to $C^{0,1/2}$ and $C^1$, respectively, in a closed neighborhood of the corner.
\end{cor}
\noindent With the exact profiles and for a fixed network continuous at the vertex, we have, uniformly in $0\le\eta\le4$,
\begin{equation}\label{eq:ordem}
u_\theta-u=\sqrt\nu\,\eta\,N_\theta(0,0)\,t^{3/2}-t^m\,W_m(\eta)+o(t^{3/2})+O(t^{m+1}) .
\end{equation}
For $m\ge2$ and $N_\theta(0,0)\ne0$, the trained component determines the order $t^{3/2}$ of the layer error, both in the uniform norm and in the root mean square error.

\subsection{Rates with and without enrichment}\label{sec:taxas}

Without enrichment, we quantify the cost of approximating incompatible data by smooth functions with bounded time derivative. With enrichment, we estimate the loss of an approximation constructed by temporal truncation of the correction. Both estimates concern the continuous functional.

\begin{teo}[optimal rates without enrichment]\label{teo:obst}
Fix $\nu,k,T,\lambda>0$. For $M>0$, let $\mathcal V_M=\{v\in C^\infty(\overline{Q_T}):\|v_t\|_\infty\le M,\ v(1,\cdot)=0\}$ and let $J$ be the functional in Eq.~\eqref{eq:J} associated with Eq.~\eqref{eq:rd}, with a penalty on the incompatible datum that is not enforced. As $M\to\infty$,
\[
\inf_{\substack{v\in\mathcal V_M\\ v(\cdot,0)=0}}J(v)=\Theta(M^{-1}),\qquad
\inf_{\substack{v\in\mathcal V_M\\ v(0,\cdot)=1}}J(v)=\Theta(M^{-1/2}),
\]
with constants depending only on $\nu,k,T,\lambda$.
\end{teo}

\begin{prop}[constructive bound with enrichment]\label{prop:constr}
Under the hypotheses of Theorem~\ref{teo:serie}, let $m\ge1$ be an integer and $\vartheta\in C^\infty([0,\infty))$ a temporal cutoff, zero on $[0,1]$ and equal to one on $[2,\infty)$. For $0<\eps<T/2$, the function $v_\eps=S_m+\vartheta(t/\eps)\,w_m$ can be written as $v_\eps=S_m+x(1-x)\,t\,N_\eps$, with $N_\eps\in C^\infty(\overline{Q_T})$, and there exists $C_m=C_m(\nu,k,T,\chi,\vartheta)$ such that
\[
\|\Lnu v_\eps-f(v_\eps)\|_{L^2(Q_T)}\le C_m\,\eps^{\,m-1/4}.
\]
\end{prop}
\noindent The proofs are in Appendices~\ref{ap:obst} and~\ref{ap:serie}. Table~\ref{tab:taxas} collects the estimates on the time scale $\eps$, with $\eps=M^{-1}$ in the unenriched case. Since $\vartheta(t/\eps)\,w_m\to w_m$ uniformly and $J(v_\eps)\to0$, situation I holds in the class of smooth corrections.

The stability estimate in Appendix~\ref{ap:estab} relates these bounds to the solution error. Under the hypotheses stated there, for $v\ge-B_0$ with $B_0\ge0$, we have $\|v-u\|_{L^2(Q_T)}\le C(T,k,B_0,\lambda)\,J(v)^{1/2}$, with a constant independent of $\nu$.

\begin{table}[!htb]\centering\small
\caption{Square root of the continuous loss as a function of the time scale $\eps$ (constraint $\|v_t\|_\infty\le1/\eps$ or temporal truncation of the correction).}\label{tab:taxas}
\begin{tabular}{lll}
\toprule
Ansatz & Situation & Square root of the loss\\
\midrule
Exact boundary data, penalized initial condition & P & infimum $\Theta(\eps^{1/4})$\\
Exact initial condition, penalized boundary data & P & infimum $\Theta(\eps^{1/2})$\\
Enrichment with $m$ terms, Eq.~\eqref{eq:ansatz} & I & $O(\eps^{\,m-1/4})$, constructive\\
Functions of Theorem~\ref{teo:errada}, exact data & II & infinite for every smooth correction\\
\bottomrule
\end{tabular}
\end{table}

\subsection{Inadmissible enrichments}

We now consider functions that reproduce the data and spatial scale of the parabolic layer but alter the cancellation of the principal derivatives.

\begin{teo}[continuous loss and sampled loss]\label{teo:errada}
Let $B_D(x,t)=\erfc\big(x/(2\sqrt{Dt})\big)$, with $D>0$ and $D\ne\nu$. Then
\[
\big\|\Lnu B_D\big\|_{L^2(\R_+)}^2=\frac{(1-\nu/D)^2\sqrt D}{4\sqrt{2\pi}}\,t^{-3/2},\qquad
\big\|\Lnu\,e^{-\eta}\big\|_{L^2(\R_+)}^2=\frac{5}{16}\sqrt\nu\,t^{-3/2}.
\]
Consequently, the ansatz $v=B+x(1-x)\,t\,N$, with $B=\chi B_D$ or $B=(1-x)e^{-\eta}$, satisfies the data in Eq.~\eqref{eq:rd} and has $J(v)=+\infty$ for every $N\in C^\infty(\overline{Q_T})$. Nevertheless, for any finite set of collocation points with minimum time $t_{\min}>0$ and every $0<\delta<t_{\min}/2$, there exists $N_\delta\in C^\infty(\overline{Q_T})$ such that $v_\delta=B+x(1-x)\,t\,N_\delta$ has zero sampled loss and $\|v_\delta-u\|_{L^2(Q_T)}=O(\delta^{3/4})$.
\end{teo}
\begin{proof}
Since $(\partial_t-D\partial_{xx})B_D=0$, we have $\Lnu B_D=(1-\nu/D)\,\partial_tB_D$, and Theorem~\ref{teo:reg} applies with $D$ in place of $\nu$. The terms involving derivatives of $\chi$ are integrable. For $e^{-\eta}$, $\Lnu e^{-\eta}=t^{-1}e^{-\eta}(\eta/2-1)$ and $\int_0^\infty e^{-2\eta}(\eta/2-1)^2d\eta=5/16$. More precisely,
\[
\Lnu\big[(1-x)e^{-\eta}\big]=t^{-1}e^{-\eta}\Big(\frac\eta2-1\Big)-\sqrt{\frac\nu t}\;e^{-\eta}\Big[\eta\Big(\frac\eta2-1\Big)+2\Big],
\]
and the second term belongs to $L^2(Q_T)$ because the square of its spatial norm is $O(t^{-1/2})$. The infinite loss corresponds to situation II in Section~\ref{sec:adm}. For the last assertion, let $N_\delta=\vartheta(t/\delta)(u-B)/[x(1-x)t]$, with $\vartheta$ as in Proposition~\ref{prop:constr}. The quotient extends smoothly to the lateral faces because $u-B$ vanishes on both, and to the initial face because $\vartheta(t/\delta)=0$ near $t=0$. Moreover, $v_\delta=u$ for $t\ge2\delta$. Since $0\le u\le e^{kt}E$ by comparison and $|B|\le Ce^{-c\eta}$ in both cases,
\[
\|v_\delta-u\|_{L^2(Q_T)}^2\le C\int_0^{2\delta}\!\!\int_0^1e^{-c\,x/\sqrt{\nu t}}\,dx\,dt\le C'\,\delta^{3/2}.
\]
\end{proof}

\section{Cavity corners}\label{sec:cav}

In the Stokes cavity, the incompatibility between the lid velocity and that of the side walls affects the gradient of the streamfunction. In this case, admissibility of the enrichment depends on the integrability of its biharmonic residual. Let $\Omega=(0,1)^2$, let $n$ be the outward normal and $\mathbf u=(\partial_y\psi,-\partial_x\psi)$ the velocity. For a lid with tangential velocity $g$ on $y=1$, the Stokes problem is
\begin{equation}\label{eq:stokes}
\Delta^2\psi=0\ \ \text{in }\Omega,\qquad \psi=0\ \ \text{in }\partial\Omega,\qquad \partial_y\psi(x,1)=g(x),\qquad \partial_n\psi=0\ \ \text{on the remaining walls}.
\end{equation}
For $g\equiv1$ the tangential velocity is discontinuous at each upper corner. In polar coordinates centered at the upper left corner, $x=r\cos\varphi$ and $y=1+r\sin\varphi$, with the lid at $\varphi=0$ and the wall at $\varphi=-\pi/2$, the leading term of the local expansion is the Taylor solution~\cite{taylor1962,stortkuhl1994},
\begin{equation}\label{eq:taylor}
\psi_T=r\,F_T(\varphi),\qquad F_T(\varphi)=\frac{\pi^2\sin\varphi-4\,\varphi\cos\varphi+2\pi\,\varphi\sin\varphi}{\pi^2-4},
\end{equation}
which is biharmonic in the interior. For an angular profile $F$ of class $C^4$, $\Delta^2(rF)=r^{-3}(\partial_\varphi^2+1)^2F$, and $F_T+F_T''=(4\pi\cos\varphi+8\sin\varphi)/(\pi^2-4)$ satisfies $(\partial_\varphi^2+1)(F_T+F_T'')=0$. Since $|D^2\psi_T|^2=r^{-2}|F_T+F_T''|^2$, with the Frobenius norm, for $0<\delta<R<1$,
\begin{equation}\label{eq:log}
\int_{-\pi/2}^{0}\!\int_\delta^R|D^2\psi_T|^2\,r\,dr\,d\varphi=\frac{4\pi}{\pi^2-4}\,\log\frac R\delta ,
\end{equation}
so that $\psi_T\notin H^2(\Omega)$, although its biharmonic residual vanishes identically. The enriched ansatz is
\begin{equation}\label{eq:cav}
\psi_\theta=\psi_T^{\rm left}+\psi_T^{\rm right}+N_\theta ,\qquad\psi_T^{\rm right}(x,y)=\psi_T^{\rm left}(1-x,y),
\end{equation}
with a penalty on the boundary data of the remainder $\rho=\psi-\psi_T^{\rm left}-\psi_T^{\rm right}$. The Taylor functions are biharmonic throughout the interior, allowing their incorporation without a spatial cutoff.

At each upper vertex, a local lifting of the data of $\rho$ is the negative of the Taylor function of the opposite upper vertex, and at each lower vertex, the negative of the sum of the two Taylor functions. These liftings are analytic and biharmonic in their respective neighborhoods. A partition of unity combines these local liftings and a smooth lifting along the walls, and subtraction of the global lifting reduces the problem to homogeneous data. Coercivity of the biharmonic form on $H_0^2(\Omega)$ yields a unique remainder $\rho\in H^2(\Omega)$. By Eq.~\eqref{eq:log}, $\psi\notin H^2(\Omega)$.

Corner expansion theory for the clamped biharmonic problem~\cite{kondratev1967,kozlov2001} gives $\rho\in H^s(\Omega)$ for every $s<1+\operatorname{Re}\mu_1$, where $\mu_1\approx3.740+1.119\,i$ is the singular exponent with the smallest real part greater than one for the opening angle $\pi/2$, a simple root of $\sin^2\big((\mu-1)\pi/2\big)=(\mu-1)^2$~\cite{moffatt1964}. Hence $\rho\in H^4(\Omega)$, and density of $C^\infty(\overline\Omega)$ in $H^4(\Omega)$, together with continuity of the trace operators, gives $\inf_{h\in C^\infty(\overline\Omega)}J(\psi_T^{\rm left}+\psi_T^{\rm right}+h)=0$. Situation I holds.

Reproducing the corner data does not ensure admissibility. Consider the function $r\,F_w(\varphi)$, with $F_w=\varphi(1+2\varphi/\pi)^2$. It satisfies the same four conditions as $F_T$ at the corner, $F_w(0)=0$, $F_w'(0)=1$, $F_w(-\pi/2)=F_w'(-\pi/2)=0$, but is not biharmonic. Since $F_w$ is cubic, $\Delta^2(rF_w)=r^{-3}(F_w+2F_w'')$, with $(F_w+2F_w'')(0)=16/\pi$. The degree of homogeneity is $1<3$, and by Lemma~\ref{lem:hom} $\Delta^2(rF_w)\notin L^2$ (situation II).

Conversely, admissibility does not ensure compatibility of the data of the remainder. When the lid velocity vanishes at the endpoints, the velocity data are compatible at the upper corners. Incorporating the Taylor functions preserves the biharmonicity of the enrichment and introduces an incompatibility in the data of the remainder.

\section{Numerical experiments}\label{sec:exp}
The experiments examine how target regularity and compatibility of the traces of the remainder are reflected in the accuracy of the enriched approximations.

\subsection{Setup}

Table~\ref{tab:config} summarizes the setup. The methods for each problem are compared using paired initialization and collocation seeds, and we report the medians of the individual errors.

\paragraph{Space--time corner.} The parameters in Eq.~\eqref{eq:rd} are
\begin{equation}\label{eq:param}
\nu=0.02,\qquad k=4,\qquad T=1 .
\end{equation}
With $z=\min\{1,\max\{0,(x-0.4)/0.5\}\}$, the cutoff is $\chi=1-10z^3+15z^4-6z^5$, of class $C^2$. The profiles $W_1$ and $W_2$ are fitted by least squares on Eq.~\eqref{eq:edo} in a basis of products of polynomials in $\eta$ with powers of $\erfc(\eta/2)$ and $e^{-\eta^2/4}$, with $W_n(0)=0$ imposed. The interior sample combines uniform points and points $(\xi_1^2,\xi_2^2)$ in equal proportions, with $\xi_1,\xi_2$ independent and uniform on $[0,1]$, with equal weights.

We compare penalization of all data, exact boundary enforcement with a penalty on the initial condition, addition of the profile $\alpha\,\erfc\big(x/(2\sqrt{\beta t})\big)$ to the network with trainable amplitude $\alpha$ and diffusivity $\beta>0$, and the enrichments in Eq.~\eqref{eq:ansatz} with $m=1,2,3$. In one control, we add $E$ to an unconstrained network and penalize all data. In the other, we enforce the data exactly via Eq.~\eqref{eq:ansatz} with $m=1$ and replace $\nu$ by $4\nu$ in the corrector.

\paragraph{Cavity.} The lids are
\begin{equation}\label{eq:tampas}
g(x)\equiv1\qquad\text{and}\qquad g(x)=16\,x^2(1-x)^2 .
\end{equation}
In addition to the Taylor functions and $rF_w$, two functions associated with the smooth lid $g_s(x)=16x^2(1-x)^2$ are added to the network,
\begin{equation}\label{eq:lev}
S_p=g_s(x)\,y^2(y-1),\qquad S_b=\sum_{n=1}^{12}g_n\sin(n\pi x)\,(y-1)\,e^{n\pi(y-1)},\qquad g_n=2\int_0^1g_s(x)\sin(n\pi x)\,dx .
\end{equation}
The polynomial lifting $S_p$ satisfies all the smooth lid and wall data and is not biharmonic. Each term of $S_b$ is biharmonic. On the lid, $S_b=0$ and $\partial_yS_b$ is the truncated projection of $g_s$ onto the sine basis, and the remaining traces on the side walls and bottom are left to the network.

\paragraph{Metrics.} For a field $q$ and its reference $q_{\rm ref}$, the relative error in $D$ is
\begin{equation}\label{eq:erro}
\mathcal E=\frac{\|q-q_{\rm ref}\|_{L^2(D)}}{\|q_{\rm ref}\|_{L^2(D)}},
\end{equation}
with $q=u_\theta$ and $D=Q_T$ at the corner and $q=(\partial_y\psi_\theta,-\partial_x\psi_\theta)$ and $D=\Omega$ in the cavity. In the corner layer, for an approximation $v$, we use the absolute error
\begin{equation}\label{eq:Ec}
E_c(t)=\Big[\frac1{b(t)}\int_0^{b(t)}|v-u_{\rm ref}|^2\,dx\Big]^{1/2},\qquad b(t)=\min\{1,4\sqrt{\nu t}\},
\end{equation}
at $t=T/2^j$, $j=0,\dots,10$, with a dedicated $4000\times16384$-point reference whose difference from the grid at half the resolution is below $1.1\times10^{-7}$ at all these times. In the cavity, let $\mathcal G$ be the uniform evaluation grid with spacing $1/48$, and let $\mathcal C=\{(0,1),(1,1)\}$ and $e(z)=|\mathbf u_\theta(z)-\mathbf u_{\rm ref}(z)|$, using the Euclidean norm. The concentration of error near the upper corners is measured by
\begin{equation}\label{eq:conc}
F(d)=\frac{\sum_{z\in\mathcal G:\,\operatorname{dist}(z,\mathcal C)<d}e(z)^2}{\sum_{z\in\mathcal G}e(z)^2},\qquad e_{\max}=\max_{z\in\mathcal G}e(z).
\end{equation}

\begin{table}[!htb]\centering\small
\caption{Experimental setup.}\label{tab:config}
\resizebox{\linewidth}{!}{\begin{tabular}{lll}
\toprule
& Space--time corner & Stokes cavity\\
\midrule
Network & \multicolumn{2}{c}{4 hidden layers of 32 neurons, tanh, double precision}\\
Optimization & \multicolumn{2}{c}{Adam (rate $2\times10^{-3}$, tenfold decay) followed by L-BFGS}\\
Budget (Adam + L-BFGS) & $2500+400$ and $5000+1500$ & $800+1500$, $1600+4000$, $3200+10000$\\
Collocation points & 512 (half near the corner) & 400, uniform\\
Points per penalized datum & 128, weight 10 & 50 per wall, weight 100\\
Reference for $\mathcal E$ & Crank--Nicolson after subtracting $E$, $1000\times2000$ & finite differences, $96^2$ and $192^2$, Richardson\\
Relative difference between grids for $\mathcal E$ & $5\times10^{-6}$ & $3\times10^{-3}$\\
\bottomrule
\end{tabular}}
\end{table}

\subsection{Space--time corner}

\begin{figure}[!htb]\centering
\includegraphics{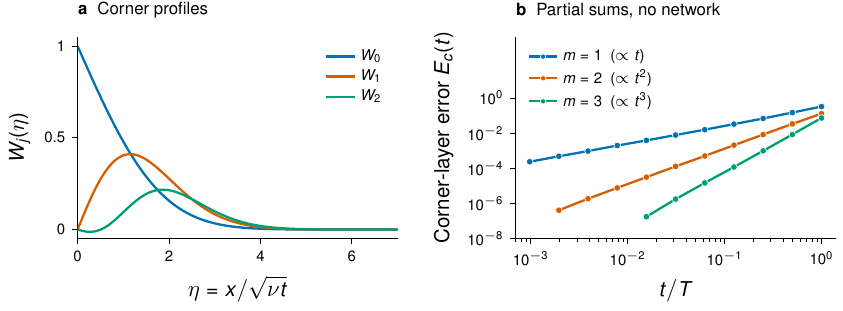}
\caption{Corner expansion for $k=4$. (a) Similarity profiles $W_j(\eta)$, $j=0,1,2$. (b) Error $E_c(t)$, Eq.~\eqref{eq:Ec}, of the partial sums with $m$ terms, without neural correction. Symbols indicate evaluation times.}\label{fig:corr}
\end{figure}

The error of the partial sums allows us to assess the contribution of the reaction correctors independently of the neural correction. The fitted profiles have a residual below $10^{-10}$ in Eq.~\eqref{eq:edo}, with $W_1'(0)\approx0.6166$ and $\max W_1\approx0.411$ (Figure~\ref{fig:corr}a). Without a network, the error $E_c$ of the partial sum with $m$ terms decays as $t^m$ for $m=1,2,3$, down to the accuracy of the reference (Figure~\ref{fig:corr}b), in agreement with Theorem~\ref{teo:serie}.

\begin{figure}[!htb]\centering
\includegraphics{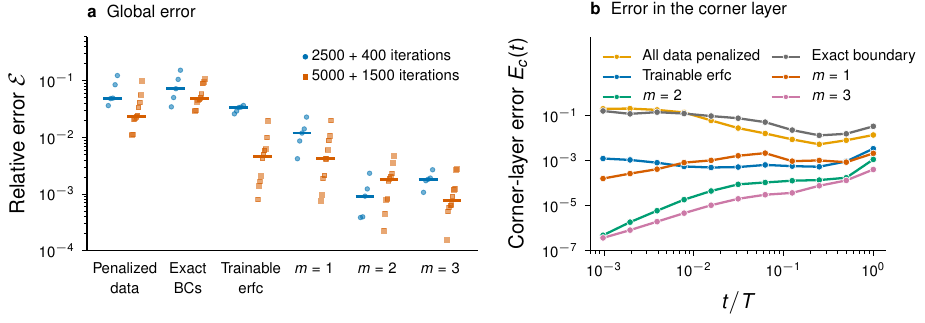}
\caption{Space--time corner. (a) Global relative error $\mathcal E$ by method. Circles and squares represent the five and ten seeds of the smaller and larger budgets, respectively, and horizontal segments represent medians. (b) Median of $E_c(t)$, Eq.~\eqref{eq:Ec}, over the ten seeds of the larger budget for each method.}\label{fig:canto}
\end{figure}

\begin{figure}[!htb]\centering
\includegraphics{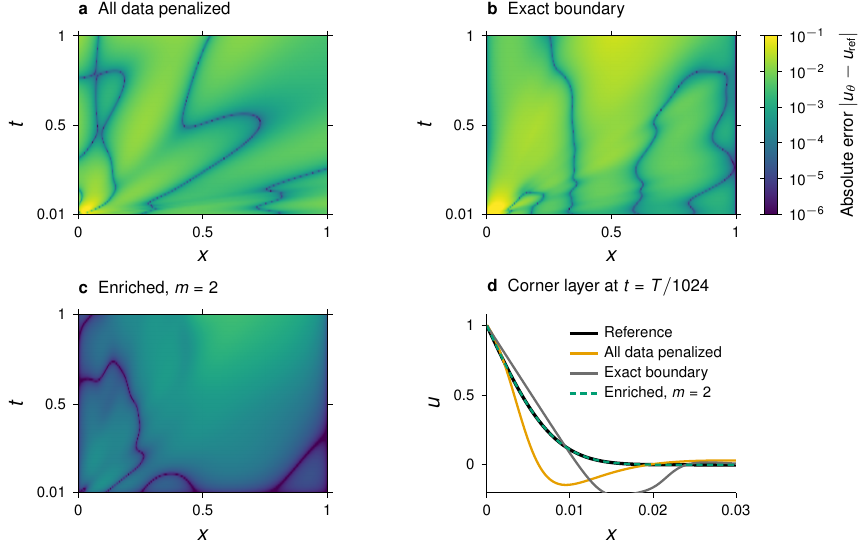}
\caption{Space--time corner, larger budget. For each method, the run with median error $\mathcal E$ among the ten seeds. (a)--(c) Absolute error $|u_\theta-u_{\rm ref}|$ on a common logarithmic scale, with all data penalized, with exact boundary data and a penalized initial condition, and with $m=2$-term enrichment. (d) Profiles near the corner at $t=T/1024$. The black curve is the reference solution.}\label{fig:campos}
\end{figure}

\begin{table}[!htb]\centering\small
\caption{Space--time corner: relative error $\mathcal E$ at both budgets and error $E_c$ in the corner layer at $t=T/1024$ (larger budget). Medians over five paired seeds at the smaller budget and ten at the larger budget for the six methods. Both controls use five seeds at each budget.}\label{tab:canto}
\setlength{\tabcolsep}{4.5pt}
\begin{tabular}{lllll}
\toprule
Method & Situation & $2500+400$ & $5000+1500$ & Layer, $T/1024$\\
\midrule
Penalized data & P & $5.0\times10^{-2}$ & $2.4\times10^{-2}$ & $1.9\times10^{-1}$\\
Exact boundary, penalized initial condition & P & $7.3\times10^{-2}$ & $4.9\times10^{-2}$ & $1.6\times10^{-1}$\\
$\erfc$ with trainable parameters & --- & $3.4\times10^{-2}$ & $4.6\times10^{-3}$ & $1.2\times10^{-3}$\\
Enrichment, $m=1$ & I & $1.2\times10^{-2}$ & $4.2\times10^{-3}$ & $1.6\times10^{-4}$\\
Enrichment, $m=2$ & I & $\mathbf{9.2\times10^{-4}}$ & $1.8\times10^{-3}$ & $4.8\times10^{-7}$\\
Enrichment, $m=3$ & I & $1.8\times10^{-3}$ & $\mathbf{7.7\times10^{-4}}$ & $\mathbf{3.6\times10^{-7}}$\\
\midrule
Control: heat corrector, penalized data & I & $2.5\times10^{-2}$ & $2.7\times10^{-3}$ & ---\\
Control: diffusivity $4\nu$, exact data & II & $1.8\times10^{-1}$ & $1.9\times10^{-1}$ & ---\\
\bottomrule
\end{tabular}
\end{table}

In the trained approximations, the effect of the number of terms on global error varies with the training budget. At the smaller budget, the one- and two-term enrichments reduce the median global error of the trainable $\erfc$ by factors of $2.8$ and $37$ (Table~\ref{tab:canto}). At the larger budget, the medians for the trainable $\erfc$ and the one-term enrichment draw close, and the two- and three-term enrichments reduce the median for the trainable $\erfc$ by factors of $2.6$ and $5.9$. The ordering of these two enrichments reverses as the budget increases, with overlap between individual errors (Figure~\ref{fig:canto}a).

The difference between enrichments is more pronounced in the corner layer. In the corner layer, at $t=T/1024$, the two- and three-term enrichments reduce the median error of the trainable $\erfc$ by more than three orders of magnitude (Table~\ref{tab:canto}). As $t$ decreases, the error increases in both unenriched formulations and decreases in the enriched approximations (Figures~\ref{fig:canto}b and~\ref{fig:campos}). For $t\le T/8$, fitting $\log E_c$ as a function of $\log t$ yields median exponents of $1.0$ and $0.9$ for $m=2$ and $m=3$.

The controls distinguish the effect of exact data enforcement from that associated with the choice of diffusivity in the heat corrector. With the heat corrector and penalized data, the global error is below that of the alternatives without the fixed singular function at both budgets. With exactly enforced data and the wrong diffusivity, the median error goes from $1.8\times10^{-1}$ to $1.9\times10^{-1}$ with longer training.

\subsection{Stokes cavity}\label{sec:cavexp}
\begin{figure}[!htb]\centering
\includegraphics{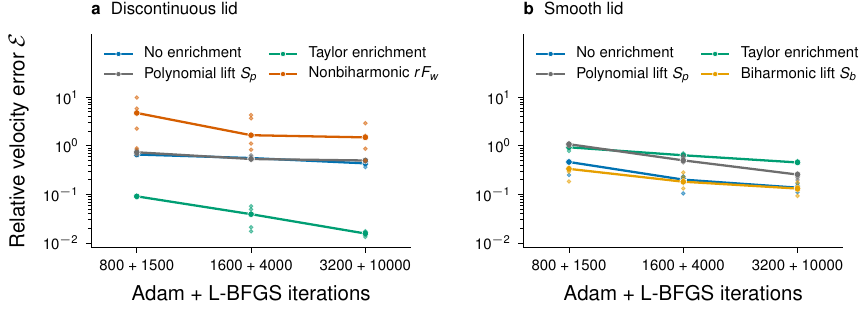}
\caption{Stokes cavity: relative velocity error $\mathcal E$ for the (a) discontinuous and (b) smooth lids. Small dots represent five paired seeds, and lines connect the medians for each method across the three training budgets.}\label{fig:cav}
\end{figure}

The effect of Taylor enrichment on velocity error depends on the compatibility of the traces of the remainder.
With a discontinuous lid, incorporating Taylor enrichment reduces the error at all three budgets, by factors of 7, 14 and 28 (Figure~\ref{fig:cav} and Table~\ref{tab:fat}). The advantage grows with training, and the five seeds range from $1.3\%$ to $1.7\%$ at the largest budget, compared with $37\%$ to $48\%$ without enrichment.

\begin{table}[!htb]\centering\small
\caption{Stokes cavity: effect of lid velocity and the function added to the network. Relative velocity error $\mathcal E$, medians over 5 seeds.}\label{tab:fat}
\begin{tabular}{lllll}
\toprule
Lid & Added function & $800+1500$ & $1600+4000$ & $3200+10000$\\
\midrule
Discontinuous & none & $66\%$ & $56\%$ & $44\%$\\
Discontinuous & Taylor (I) & $9.1\%$ & $3.9\%$ & $\mathbf{1.6\%}$\\
Discontinuous & polynomial lifting $S_p$ & $74\%$ & $54\%$ & $50\%$\\
Discontinuous & $rF_w$ (II) & $475\%$ & $166\%$ & $150\%$\\
\midrule
Smooth & none & $47\%$ & $20\%$ & $14\%$\\
Smooth & Taylor & $94\%$ & $64\%$ & $46\%$\\
Smooth & polynomial lifting $S_p$ & $108\%$ & $50\%$ & $26\%$\\
Smooth & truncated biharmonic corrector $S_b$ & $34\%$ & $18\%$ & $13\%$\\
\bottomrule
\end{tabular}
\end{table}

Comparison with the other enrichments allows us to examine the role of residual integrability and reproduction of boundary data. With a discontinuous lid, $rF_w$ multiplies the median error of the unenriched network by $7.2$, $3.0$ and $3.4$ at the three budgets, and the polynomial lifting keeps it close to that value (Table~\ref{tab:fat}). With a smooth lid, Taylor enrichment multiplies this error by $2.0$, $3.2$ and $3.3$, and the polynomial lifting also increases the medians. At the largest budget, the truncated biharmonic corrector yields a median error of $13\%$, compared with $14\%$ without enrichment.

\begin{figure}[!htb]\centering
\includegraphics{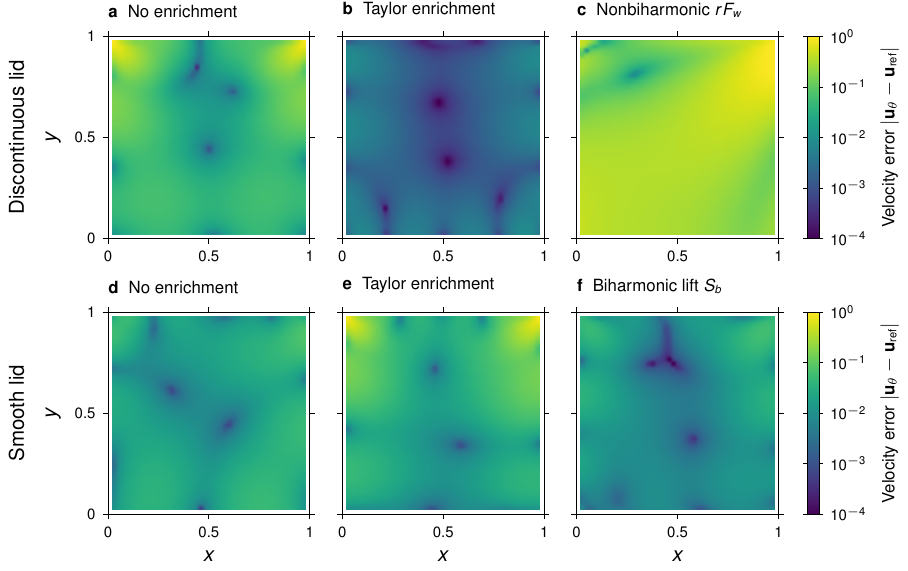}
\caption{Stokes cavity, largest budget, one seed: magnitude of the velocity error on a common logarithmic scale. (a)--(c) Discontinuous lid: without enrichment, with Taylor enrichment and with $rF_w$. (d)--(f) Smooth lid: without enrichment, with Taylor enrichment and with the truncated biharmonic corrector $S_b$.}\label{fig:mapcav}
\end{figure}

The error maps show how enrichment changes the spatial distribution of velocity error. In the run in Figure~\ref{fig:mapcav}, with a discontinuous lid, Taylor enrichment reduces $F(0.2)$, Eq.~\eqref{eq:conc}, from $66\%$ to $18\%$ and $e_{\max}$ from $0.90$ to $9\times10^{-3}$. With a smooth lid, $F(0.2)$ increases from $17\%$ to $71\%$. With $rF_w$ and a discontinuous lid, the error is distributed throughout the cavity.

\section{Discussion}\label{sec:disc}

Interpreting the observed errors requires distinguishing continuous loss from sampled loss. Theorem~\ref{teo:errada} shows that an inadmissible enrichment can have zero loss on a finite sample, and in both problems the inadmissible enrichments produced large global errors.

In the parabolic problem, exact data enforcement and target regularity play distinct roles. The heat corrector allows the data to be satisfied but leaves the network with an unbounded target. Including the reaction terms regularizes this target and produces the largest gain in accuracy near the corner. The exponents fitted over the evaluation interval fall below the orders of the partial sums and the asymptotic order predicted by Eq.~\eqref{eq:ordem} for exact profiles and networks with nonzero value at the vertex.

In the cavity, Taylor enrichment remains biharmonic for both lids, and the reversal of its effect on error accompanies the change in compatibility of the data of the remainder. In the run in Figure~\ref{fig:mapcav}, the fraction of squared error near the upper corners is larger when the data of the remainder are incompatible, for both discontinuous and smooth lids.

Applying the criterion depends on identifying the leading singularity. In the parabolic problem, diffusivity and the jump in the data determine the heat corrector~\cite{flyer2003,chen2011}. In the cavity, the experiments cover the Stokes regime. With inertia, subsequent terms of the corner expansion depend on the Reynolds number~\cite{hancock1981,botella1998}.

\section{Concluding Remarks}\label{sec:concl}

Reproduction of corner data is compatible both with admissible enrichments and with functions that make the continuous loss infinite for every smooth correction. For homogeneous enrichments with lower-order terms in $L^2$, local admissibility requires that the degree of homogeneity exceed the integrability threshold or that the enrichment belong to the kernel of the operator. Among admissible enrichments, the choice also depends on the traces of the remainder and the regularity of the network target.

In the reaction--diffusion problem, enrichment with the heat corrector satisfies the data and leaves the network with an unbounded target. Including the first reaction corrector makes the target continuous at the corner, and including the second allows it to be extended with continuous first derivatives. Without enrichment, the optimal rates for the infimum of the loss under a time derivative constraint depend on which datum is enforced exactly. With enrichment, the order of the constructive bound increases with the number of terms incorporated. The possibility of achieving zero sampled loss when the continuous loss is infinite makes checking admissibility a step to be taken before training. In the experiments, the reaction correctors provide the largest gain in accuracy in the corner layer, and the controls with incorrect diffusivity in the parabolic problem and a nonbiharmonic angular profile in the cavity exhibit the largest median global errors in their respective comparisons. In the Stokes cavity, Taylor enrichment reduces the error when it eliminates the incompatibility in the data of the remainder and increases it when it introduces that incompatibility.

Construction of the enrichment starts from the leading singularity, determined by the operator, the local geometry and the data. Incorporating it into the network requires checking the integrability of the strong residual and the regularity of the problem left for the trainable component.

\appendix
\section{Proof of Theorem~\ref{teo:obst}}\label{ap:obst}

Fix $\nu,k,T,\lambda>0$ and write
\[
R(v)=\Lnu v-f(v),\qquad f(v)=kv(1-v).
\]
With $\mathcal V_M$ defined in Theorem~\ref{teo:obst}, let
\begin{align*}
I_{\rm ini}(M)
&=\inf_{\substack{v\in\mathcal V_M\\v(\cdot,0)=0,\ v(1,\cdot)=0}}
\left\{\|R(v)\|_{L^2(Q_T)}^2
+\lambda\|v(0,\cdot)-1\|_{L^2(0,T)}^2\right\},\\
I_{\rm lat}(M)
&=\inf_{\substack{v\in\mathcal V_M\\v(0,\cdot)=1,\ v(1,\cdot)=0}}
\left\{\|R(v)\|_{L^2(Q_T)}^2
+\lambda\|v(\cdot,0)\|_{L^2(0,1)}^2\right\}.
\end{align*}
We shall prove that, for sufficiently large $M$,
\begin{equation}\label{eq:obst-ap}
c_1M^{-1}\le I_{\rm ini}(M)\le C_1M^{-1},
\qquad
c_2M^{-1/2}\le I_{\rm lat}(M)\le C_2M^{-1/2},
\end{equation}
with positive constants independent of $M$.

\begin{proof}
In both constructions for the upper bounds, we shall solve
Eq.~\eqref{eq:rd} with modified, smooth data taking values in
$[0,1]$ and compatible to all orders at the initial vertices.
Since $f(0)=f(1)=0$, the comparison principle gives $0\le v\le1$.
Local existence, continuation of bounded solutions and
parabolic regularity up to the boundary give
$v\in C^\infty(\overline{Q_T})$
\cite{lieberman1996}.

For these solutions, $z=v_t$ satisfies
\[
\Lnu z=f'(v)z,\qquad f'(v)=k(1-2v)\le k.
\]
Applying the maximum principle to $\pm e^{-kt}z$, we obtain
\begin{equation}\label{eq:obst-max}
\|v_t\|_{L^\infty(Q_T)}
\le e^{kT}\max\left\{
\|v_t(\cdot,0)\|_\infty,
\|v_t(0,\cdot)\|_\infty,
\|v_t(1,\cdot)\|_\infty
\right\}.
\end{equation}

\emph{1. Initial condition enforced.}
For every admissible function in the definition of $I_{\rm ini}(M)$,
continuity at the vertex and the constraint on the time derivative
give
\[
v(0,0)=0,\qquad v(0,t)\le Mt.
\]
If $M\ge T^{-1}$, it follows that
\[
J(v)\ge\lambda\int_0^{1/M}(1-Mt)^2\,dt
=\frac{\lambda}{3M}.
\]

For the upper bound, choose $G\in C^\infty([0,\infty))$
with $0\le G\le1$, vanishing in a neighborhood of zero and equal to one
on $[1,\infty)$. Fix
\[
0<c\le\frac{e^{-kT}}{\|G'\|_\infty}
\]
and consider the solution of
\[
\Lnu v=f(v),\qquad
v(x,0)=0,\qquad v(0,t)=G(cMt),\qquad v(1,t)=0.
\]
The data are constant in a neighborhood of each initial
vertex and satisfy the compatibility conditions to all
orders. Since $v_t(\cdot,0)=0$,
Eq.~\eqref{eq:obst-max} gives
\[
\|v_t\|_\infty\le e^{kT}cM\|G'\|_\infty\le M.
\]
The interior residual vanishes. Therefore,
\[
I_{\rm ini}(M)\le J(v)
=\lambda\int_0^T|1-G(cMt)|^2\,dt
\le\frac{\lambda}{cM}\int_0^1|1-G(s)|^2\,ds.
\]
This proves the first estimate in~\eqref{eq:obst-ap}.

\emph{2. Lateral condition enforced: lower bound.}
Suppose, by contradiction, that there exist a sequence
$M\to\infty$ and admissible functions $v=v_M$ such that
\begin{equation}\label{eq:obst-contr}
J(v)=o(M^{-1/2}).
\end{equation}
We introduce the variables
\[
x=\sqrt{\frac{\nu}{M}}\,y,\qquad t=\frac{s}{M},
\qquad
V(y,s)=v\!\left(\sqrt{\frac{\nu}{M}}\,y,\frac{s}{M}\right)
\]
and denote by $\widetilde R$ the residual $R(v)$ in the same
variables. For each fixed $\delta>0$ and sufficiently large $M$,
the rectangle $D_\delta=(0,1)\times(0,\delta)$ is
contained in the rescaled domain. There,
\begin{equation}\label{eq:obst-escala}
V_s-V_{yy}=F_M,\qquad
F_M=\frac{f(V)+\widetilde R}{M},\qquad
|V_s|\le1,\qquad V(0,s)=1.
\end{equation}

By the change of variables and~\eqref{eq:obst-contr},
\begin{align}
\|V(\cdot,0)\|_{L^2(0,1)}^2
&\le\sqrt{\frac M\nu}\,\frac{J(v)}{\lambda}
=o(1),\label{eq:obst-traco}\\
\left\|\frac{\widetilde R}{M}\right\|_{L^2(D_\delta)}^2
&\le\frac{J(v)}{\sqrt{\nu M}}
=o(1).\label{eq:obst-res}
\end{align}
From $|V_s|\le1$ and~\eqref{eq:obst-traco} we obtain
\begin{equation}\label{eq:obst-V}
\|V(\cdot,s)\|_{L^2(0,1)}
\le\|V(\cdot,0)\|_{L^2(0,1)}+s
=o(1)+s,
\end{equation}
uniformly for $0\le s\le\delta$.
Since $|f(V)|\le k(|V|+|V|^2)$, we have
\[
\frac1M\|f(V)\|_{L^1(D_\delta)}
\le\frac{k}{M}\left(
|D_\delta|^{1/2}\|V\|_{L^2(D_\delta)}
+\|V\|_{L^2(D_\delta)}^2\right)=o(1).
\]
Together with~\eqref{eq:obst-res}, this implies
$\|F_M\|_{L^1(D_\delta)}=o(1)$.

Choose $\phi\in C^\infty([0,1])$ such that
\[
\phi(0)=0,\qquad \phi'(0)=1,\qquad
\phi(1)=\phi'(1)=0,\qquad \|\phi\|_{L^1(0,1)}<\frac12.
\]
For example, one can take $\phi(y)=y\zeta(y)$, with
$\zeta$ smooth, equal to one near zero and with sufficiently
small support. Multiplying
\eqref{eq:obst-escala} by $\phi$ and integrating twice
by parts in $y$, we obtain
\[
\int_0^1V_{yy}(y,s)\phi(y)\,dy
=1+\int_0^1V(y,s)\phi''(y)\,dy,
\]
since $V(0,s)=1$. Hence,
\begin{align*}
\delta
&=\iint_{D_\delta}V_s\phi\,dy\,ds
-\iint_{D_\delta}V\phi''\,dy\,ds
-\iint_{D_\delta}F_M\phi\,dy\,ds\\
&\le\delta\|\phi\|_{L^1(0,1)}
+\|\phi''\|_{L^2(0,1)}
\int_0^\delta\|V(\cdot,s)\|_{L^2(0,1)}\,ds
+\|\phi\|_\infty\|F_M\|_{L^1(D_\delta)}\\
&\le\delta\|\phi\|_{L^1(0,1)}
+\frac{\delta^2}{2}\|\phi''\|_{L^2(0,1)}+o(1).
\end{align*}
Fixing $\delta>0$ so that
\[
\|\phi\|_{L^1(0,1)}
+\frac{\delta}{2}\|\phi''\|_{L^2(0,1)}<1
\]
and letting $M\to\infty$, we arrive at a contradiction.
Thus,
\[
\liminf_{M\to\infty}M^{1/2}I_{\rm lat}(M)>0.
\]

\emph{3. Lateral condition enforced: upper bound.}
Choose $P\in C^\infty([0,\infty))$, with $0\le P\le1$,
equal to one near zero and vanishing on $[1,\infty)$.
For $\eps=A/M$, with $A>0$ to be fixed, consider
\[
\Lnu v=f(v),\qquad
v(x,0)=P\!\left(\frac{x}{\sqrt{\nu\eps}}\right),
\qquad v(0,t)=1,\qquad v(1,t)=0.
\]
For sufficiently large $M$, the initial profile agrees
with the lateral data in neighborhoods of both endpoints.
Moreover,
\[
\|v_t(\cdot,0)\|_\infty
\le\eps^{-1}\|P''\|_\infty+\frac{k}{4},
\qquad
v_t(0,t)=v_t(1,t)=0.
\]
Fixing $A>2e^{kT}\|P''\|_\infty$,
Eq.~\eqref{eq:obst-max} ensures $\|v_t\|_\infty\le M$
for sufficiently large $M$. Since $R(v)=0$,
\[
I_{\rm lat}(M)\le J(v)
=\lambda\sqrt{\nu\eps}\int_0^1P(y)^2\,dy
\le C_2M^{-1/2}.
\]
This completes the proof of~\eqref{eq:obst-ap}.
\end{proof}

\section{Corner expansion and constructive bound}\label{ap:serie}

In this appendix, $\nu,k,T>0$ are fixed, $u$ is the bounded
solution of Eq.~\eqref{eq:rd} and $\chi\in C^\infty([0,1])$
is the spatial cutoff of Section~\ref{sec:canto}.
The comparison principle gives $0\le u\le1$.
For $t>0$, the solution is smooth up to the lateral faces
\cite{lieberman1996}.
The constants $C,c>0$ in the estimates below may vary
from one occurrence to the next.

\subsection{Proof of Theorem~\ref{teo:serie}}

\begin{proof}
\emph{1. Construction of the profiles.}
For $\eta=x/\sqrt{\nu t}$ and any function
$W\in C^2([0,\infty))$, we have
\begin{equation}\label{eq:ap-similaridade}
\Lnu\big(t^nW(\eta)\big)
=t^{n-1}\left(nW-\frac{\eta}{2}W'-W''\right).
\end{equation}
The profile $W_0(\eta)=\erfc(\eta/2)$ makes the expression in
parentheses vanish for $n=0$ and satisfies $W_0(0)=1$ and
$W_0(\infty)=0$. For $n\ge1$, matching the
coefficient of $t^{n-1}$ in $f(\sum_jt^jW_j)$ gives
\[
H_n(\eta)
=k\left(W_{n-1}(\eta)
-\sum_{\substack{a+b=n-1\\a,b\ge0}}W_a(\eta)W_b(\eta)\right).
\]
We shall construct the solution of~\eqref{eq:edo} recursively.

Let
\[
G_\tau(y)=\frac1{\sqrt{4\pi\tau}}e^{-y^2/(4\tau)},
\qquad
K_\tau(y,z)=G_\tau(y-z)-G_\tau(y+z),
\qquad y,z>0,
\]
and let $\mathcal H_+(\tau)$ be the Dirichlet heat semigroup on the
half-line, with unit diffusivity, given by
\[
(\mathcal H_+(\tau)h)(y)=\int_0^\infty K_\tau(y,z)h(z)\,dz.
\]
Suppose we have constructed $W_0,\ldots,W_{n-1}$, smooth and with
Gaussian decay. Duhamel's formula for the problem
\[
\partial_t Z_n-\partial_{yy}Z_n
=t^{n-1}H_n(y/\sqrt t),\qquad
Z_n(0,t)=0,\qquad Z_n(y,0)=0
\]
is
\[
Z_n(y,t)=\int_0^t
s^{n-1}\mathcal H_+(t-s)\big[H_n(\cdot/\sqrt s)\big](y)\,ds.
\]
The change of variables $s=tr$, $z=\sqrt t\,\zeta$ in the kernel
shows that $Z_n(y,t)=t^nW_n(y/\sqrt t)$, with
\begin{equation}\label{eq:ap-duhamel}
W_n(\eta)=\int_0^1r^{n-1}
\int_0^\infty K_{1-r}(\eta,z)
H_n(z/\sqrt r)\,dz\,dr.
\end{equation}
Parabolic regularity in the interior and up to the face $y=0$,
on time intervals bounded away from zero, gives
$W_n\in C^\infty([0,\infty))$. The identity
\eqref{eq:ap-similaridade}, with unit diffusivity,
yields the equation in~\eqref{eq:edo}, and the condition at
$\eta=0$ follows from the representation~\eqref{eq:ap-duhamel}.

\emph{2. Decay, uniqueness and sign.}
By induction, there exist $C,a>0$ such that
$|H_n(\eta)|\le Ce^{-a\eta^2}$. Since
$0\le K_{1-r}(\eta,z)\le G_{1-r}(\eta-z)$,
convolution of Gaussians gives, for $0<r<1$,
\begin{align*}
\int_0^\infty K_{1-r}(\eta,z)e^{-az^2/r}\,dz
&\le
\int_{\mathbb R}G_{1-r}(\eta-z)e^{-az^2/r}\,dz\\
&=\left(\frac{r}{r+4a(1-r)}\right)^{1/2}
\exp\!\left(-\frac{a\eta^2}{r+4a(1-r)}\right)\\
&\le e^{-c\eta^2},
\end{align*}
with $c=\min\{a,1/4\}$. Therefore,
$|W_n(\eta)|\le Ce^{-c\eta^2}$, which establishes the condition
at infinity and closes the induction for the profiles.

The same type of estimate holds for all derivatives.
Indeed, Eq.~\eqref{eq:edo} implies
\[
W_n'(\eta)=e^{-\eta^2/4}
\left[
W_n'(0)+\int_0^\eta e^{z^2/4}
\big(nW_n(z)-H_n(z)\big)\,dz
\right].
\]
Reducing the Gaussian exponent, if necessary, to a
value below $1/4$, we obtain
$|W_n'(\eta)|\le Ce^{-c'\eta^2}$ for some $c'>0$.
The differential equation and its derivatives successively give
\begin{equation}\label{eq:ap-perfis}
|W_n^{(q)}(\eta)|\le C_{nq}e^{-c_{nq}\eta^2},
\qquad q\ge0.
\end{equation}
In this argument, polynomial factors in $\eta$ are
absorbed by reducing the Gaussian exponent.

For uniqueness, the difference $Z$ of two solutions satisfies
\[
nZ-\frac{\eta}{2}Z'-Z''=0,\qquad Z(0)=Z(\infty)=0.
\]
If $Z$ took a positive value, it would attain a positive
maximum at an interior point, where $Z'=0$ and $Z''\le0$,
contradicting the equation and $n>0$. The same argument
applied to $-Z$ gives $Z\equiv0$.

For $n=1$, we have $H_1=kW_0(1-W_0)>0$ in $(0,\infty)$.
Strict positivity of $K_\tau(y,z)$ for $y,z,\tau>0$
implies $W_1(\eta)>0$ for $\eta>0$. Moreover,
\[
\partial_yK_\tau(0,z)=\frac{z}{\tau}G_\tau(z)>0,
\qquad
\int_0^\infty\partial_yK_\tau(0,z)\,dz
=\frac1{\sqrt{\pi\tau}}.
\]
Since $(1-r)^{-1/2}$ is integrable on $(0,1)$ and $H_1$
is bounded, differentiation of~\eqref{eq:ap-duhamel} at
$\eta=0$ is justified and yields $W_1'(0)>0$.

\emph{3. Residual of the partial sum.}
Fix $m\ge1$ and write
\[
U_m(x,t)=\sum_{n=0}^{m-1}t^nW_n(\eta),
\qquad S_m=\chi U_m,\qquad w_m=u-S_m.
\]
Define
\[
D_m=\Lnu U_m-f(U_m),\qquad
D_m^\chi=\Lnu S_m-f(S_m).
\]
By the recurrence~\eqref{eq:edo}, the coefficients of the
powers $t^q$, $0\le q\le m-2$, in $D_m$ vanish.
Thus,
\[
D_m=\sum_{q=m-1}^{2m-2}t^q A_{mq}(\eta),
\]
where the $A_{mq}$ are linear combinations of profiles
and products of profiles. From~\eqref{eq:ap-perfis} and the
identities
\[
\partial_x\eta=(\nu t)^{-1/2},\qquad
\partial_t\eta=-\frac{\eta}{2t}
\]
it follows that, for fixed $i,j\ge0$,
\[
|\partial_x^i\partial_t^j D_m(x,t)|
\le C t^{m-1-i/2-j}e^{-c\eta^2},
\qquad 0<t\le T.
\]

For the sum with cutoff, we have
\begin{equation}\label{eq:ap-defeito}
D_m^\chi
=\chi D_m+\chi f(U_m)-f(\chi U_m)
-\nu\chi''U_m-2\nu\chi'\partial_xU_m.
\end{equation}
The last three contributions are supported in a region
$x\ge d>0$. In this region, for any $a>0$ and $q\ge0$,
\[
t^{-q}e^{-ax^2/(\nu t)}
\le C_{a,q,d,\nu,T}e^{-ax^2/(2\nu t)}.
\]
The same estimate absorbs the powers of $t^{-1}$ that
arise upon differentiating~\eqref{eq:ap-defeito}. We conclude that
\begin{equation}\label{eq:ap-defeito-est}
|\partial_x^i\partial_t^j D_m^\chi(x,t)|
\le C t^{m-1-i/2-j}e^{-c\eta^2},
\qquad 0\le x\le1,\quad0<t\le T.
\end{equation}

\emph{4. Gaussian estimate of the remainder.}
The function $w_m$ satisfies
\begin{equation}\label{eq:ap-resto}
\Lnu w_m-b_mw_m=-D_m^\chi,\qquad
b_m=k(1-u-S_m),
\end{equation}
with zero lateral data and zero initial trace in $L^2(0,1)$.
Indeed, $u(\cdot,t)$ and $S_m(\cdot,t)$ are uniformly
bounded and converge to zero for each $x\in(0,1)$ as
$t\downarrow0$. Moreover, $b_m$ is bounded in $Q_T$.

Choose $a\in(0,1/4)$ smaller than the Gaussian exponent
in~\eqref{eq:ap-defeito-est} for $i=j=0$ and consider
\[
Z(x,t)=A t^m e^{-a\eta^2}.
\]
A direct calculation gives
\[
(\Lnu-b_m)Z
=A t^{m-1}e^{-a\eta^2}
\left[m+2a+(a-4a^2)\eta^2-tb_m\right].
\]
Since $a-4a^2>0$, there exist $t_*>0$ and $A>0$ such that
\[
(\Lnu-b_m)Z\ge |D_m^\chi|,
\qquad 0<t\le t_*.
\]

To justify comparison at the initial vertex, let
$q_\pm=\pm w_m-Z$ and $(q_\pm)_+=\max\{q_\pm,0\}$.
We have $(\Lnu-b_m)q_\pm\le0$ and $q_\pm\le0$ on the lateral
faces. For $0<\tau<t\le t_*$, multiplying the
inequality by $(q_\pm)_+$ and integrating by parts give
\[
\frac12\frac{d}{dt}\|(q_\pm)_+\|_2^2
+\nu\|\partial_x(q_\pm)_+\|_2^2
\le\|b_m\|_\infty\|(q_\pm)_+\|_2^2.
\]
By Gronwall's inequality,
\[
\|(q_\pm)_+(\cdot,t)\|_2^2
\le e^{2\|b_m\|_\infty(t-\tau)}
\|(q_\pm)_+(\cdot,\tau)\|_2^2.
\]
The right-hand side tends to zero as $\tau\downarrow0$.
Therefore,
\begin{equation}\label{eq:ap-gauss}
|w_m(x,t)|\le Ct^m e^{-a\eta^2},
\qquad 0\le x\le1,\quad0<t\le t_*.
\end{equation}
Since $e_m=u-U_m=w_m+(\chi-1)U_m$ and the second term is
exponentially small in $1/t$, it follows that
$\|e_m(\cdot,t)\|_\infty\le C_mt^m$.

\emph{5. Derivative estimates.}
Fix $0<\tau<t_*/2$ and introduce
\[
y=\frac{x}{\sqrt{\nu\tau}},\qquad s=\frac{t}{\tau},
\qquad \ell_\tau=\frac1{\sqrt{\nu\tau}}.
\]
We shall denote by $\widehat h(y,s)=h(\sqrt{\nu\tau}\,y,\tau s)$
the function $h$ in these variables. In
$(0,\ell_\tau)\times(1/2,2)$, the function
$Z_\tau=\tau^{-m}\widehat w_m$ satisfies
\begin{equation}\label{eq:ap-reescala}
\partial_sZ_\tau-\partial_{yy}Z_\tau
=\tau\widehat b_m Z_\tau
-\tau^{1-m}\widehat D_m^\chi,
\qquad Z_\tau(0,s)=Z_\tau(\ell_\tau,s)=0.
\end{equation}
By~\eqref{eq:ap-defeito-est} and~\eqref{eq:ap-gauss},
\begin{align}
|Z_\tau(y,s)|&\le Ce^{-cy^2},\label{eq:ap-Z}\\
\left|\partial_y^i\partial_s^j
\big(\tau^{1-m}\widehat D_m^\chi\big)(y,s)\right|
&\le C_{ij}e^{-c_{ij}y^2}.\label{eq:ap-D}
\end{align}
The constants are independent of $\tau$.

To obtain uniform estimates for the coefficients,
we observe that $\widehat u$ satisfies
\[
\partial_s\widehat u-\partial_{yy}\widehat u
=\tau f(\widehat u),\qquad 0\le\widehat u\le1,
\]
with constant lateral data. Local parabolic
estimates in $W^{2,1}_q$, with $q>3$, the parabolic Sobolev
embedding and Schauder estimates in the interior and up to
the lateral boundary~\cite{lieberman1996} yield,
by iteration, uniform bounds for all derivatives of
$\widehat u$ on cylinders of fixed radius strictly
contained in the time strip $(1/2,2)$. The same bounds
for $\widehat S_m$ follow from its explicit expression
and~\eqref{eq:ap-perfis}. Consequently,
$\widehat b_m$ has uniformly bounded parabolic Hölder norms of
any fixed order on these
cylinders.

More precisely, for $y_0\in[0,\ell_\tau]$, consider
concentric cylinders of fixed radii centered at $(y_0,1)$,
intersected with the spatial strip $(0,\ell_\tau)$.
For sufficiently small $\tau$, each cylinder meets
at most one lateral face. On these cylinders,
\[
e^{-cy^2}\le C'e^{-c'y_0^2}
\]
for some $c'>0$ independent of $y_0$ and $\tau$.
Estimates~\eqref{eq:ap-Z}--\eqref{eq:ap-D} thus give
bounds of order $e^{-c'y_0^2}$ for the uniform
norm of $Z_\tau$ and for the Hölder norms of the
nonhomogeneous term in~\eqref{eq:ap-reescala}.
Applying local Schauder estimates successively
on cylinders of decreasing radii, we obtain
\[
|\partial_y^i\partial_s^j Z_\tau(y_0,1)|
\le C_{ij}e^{-c_{ij}y_0^2}.
\]
The constants are also uniform on cylinders that
meet the boundary, since the lateral data of $Z_\tau$
vanish and the faces are flat.

Returning to the original variables and taking $\tau=t$,
we conclude that
\begin{equation}\label{eq:ap-w-der}
|\partial_x^i\partial_t^j w_m(x,t)|
\le C t^{m-i/2-j}e^{-cx^2/(\nu t)},
\qquad 0\le x\le1,\quad0<t<t_0.
\end{equation}
Finally, the derivatives of $(\chi-1)U_m$ satisfy
the same estimate, by~\eqref{eq:ap-perfis} and the
separation of the support of $\chi-1$ from $x=0$.
The identity $e_m=w_m+(\chi-1)U_m$ yields
\eqref{eq:derivadas}.
\end{proof}

\subsection{Proof of Corollary~\ref{cor:alvo}
and Eq.~\eqref{eq:ordem}}

\begin{proof}
\emph{1. Target expansion.}
For $x$ sufficiently close to zero, $\chi(x)=1$ and,
by the expansion with $m+1$ terms,
\begin{equation}\label{eq:ap-w-principal}
w_m(x,t)=t^mW_m(\eta)+e_{m+1}(x,t).
\end{equation}
If $\eta$ belongs to a compact subset of $(0,\infty)$, then
$x=\sqrt{\nu t}\,\eta$ and $(1-x)^{-1}=1+O(\sqrt t)$,
uniformly on that compact set. Using
$\|e_{m+1}(\cdot,t)\|_\infty=O(t^{m+1})$, we obtain
\[
N_m^\star(x,t)
=\frac{w_m(x,t)}{x(1-x)t}
=\frac{t^{m-3/2}}{\sqrt\nu}
\left[\frac{W_m(\eta)}{\eta}+O(\sqrt t)\right].
\]
For $m=1$, positivity of $W_1$ shows that, for
each fixed $\eta>0$,
\[
\lim_{t\downarrow0}
t^{1/2}N_m^\star(\sqrt{\nu t}\,\eta,t)
=\frac{W_1(\eta)}{\sqrt\nu\,\eta}>0.
\]

\emph{2. Estimates up to the lateral faces.}
Since $w_m(0,t)=0$, for $t>0$ we have
\begin{equation}\label{eq:ap-divisao}
\frac{w_m(x,t)}x
=\int_0^1\partial_xw_m(\sigma x,t)\,d\sigma.
\end{equation}
The identity also defines the quotient at $x=0$.
Differentiating under the integral sign and applying
\eqref{eq:ap-w-der}, we obtain, for $0\le x\le1/2$,
\begin{align}
|N_m^\star(x,t)|&\le Ct^{m-3/2},\label{eq:ap-N0}\\
|\partial_xN_m^\star(x,t)|&\le Ct^{m-2},\label{eq:ap-Nx}\\
|\partial_tN_m^\star(x,t)|&\le Ct^{m-5/2}.\label{eq:ap-Nt}
\end{align}
For example, the spatial derivative of the right-hand side
of~\eqref{eq:ap-divisao} is
$\int_0^1\sigma\,\partial_{xx}w_m(\sigma x,t)\,d\sigma$.
The remaining estimates follow from the same identity and
differentiation of the factor $1/[t(1-x)]$.

For $x\ge1/2$, we use the condition $w_m(1,t)=0$ and the
identity
\[
\frac{w_m(x,t)}{1-x}
=-\int_0^1\partial_xw_m(x+\sigma(1-x),t)\,d\sigma.
\]
All points of the integration segment are bounded away
from zero. By~\eqref{eq:ap-w-der}, the quotient and its
derivatives decay exponentially in $1/t$, even after
division by $xt$.

\emph{3. Integrability for $m=1$.}
For sufficiently small $t$, we divide the spatial
interval into $(0,\sqrt{\nu t})$,
$(\sqrt{\nu t},1/2)$ and $(1/2,1)$.
On the first interval,~\eqref{eq:ap-N0} gives
\[
\int_0^{\sqrt{\nu t}}|N_m^\star(x,t)|^2\,dx
\le Ct^{-1}\sqrt{\nu t}\le Ct^{-1/2}.
\]
On the second, estimate~\eqref{eq:ap-gauss} applied
directly to the numerator yields
\[
|N_m^\star(x,t)|
\le\frac{C}{x}e^{-cx^2/(\nu t)}.
\]
Thus,
\[
\int_{\sqrt{\nu t}}^{1/2}|N_m^\star(x,t)|^2\,dx
\le\frac{C}{\sqrt{\nu t}}
\int_1^\infty\eta^{-2}e^{-2c\eta^2}\,d\eta
\le Ct^{-1/2}.
\]
The contribution of the third interval is exponentially
small. Since $\int_0^{t_0}t^{-1/2}\,dt<\infty$ and the
quotient is smooth up to the lateral faces for $t>0$,
it follows that $N_m^\star\in L^2(Q_T)$.

\emph{4. Regularity for $m=2$ and $m=3$.}
In both cases,~\eqref{eq:ap-N0} allows us to extend
$N_m^\star$ continuously by zero at $t=0$.

For $m=2$, estimates
\eqref{eq:ap-Nx}--\eqref{eq:ap-Nt} give
\[
|\partial_xN_m^\star|\le C,\qquad
|\partial_tN_m^\star|\le Ct^{-1/2}.
\]
Hence, for $0\le s\le t$ and $x,y$ in a neighborhood
of zero,
\begin{align*}
|N_m^\star(x,t)-N_m^\star(y,s)|
&\le C|x-y|+C\int_s^t\tau^{-1/2}\,d\tau\\
&\le C|x-y|+2C|t-s|^{1/2}.
\end{align*}
This establishes Hölder continuity with exponent
$1/2$ in the Euclidean metric.

For $m=3$, we have
\[
|N_m^\star|\le Ct^{3/2},\qquad
|\partial_xN_m^\star|\le Ct,\qquad
|\partial_tN_m^\star|\le Ct^{1/2}.
\]
Both derivatives converge uniformly to zero as
$t\downarrow0$. The time derivative of the extension at
$t=0$ vanishes, since $N_m^\star(x,t)/t=O(t^{1/2})$,
and the spatial derivative vanishes by the very definition of the
extension. Therefore, $N_m^\star$ belongs to $C^1$ in a
closed neighborhood of the corner.

\emph{5. Order of the error of the enriched approximation.}
Fix a network $N_\theta$ continuous at $(0,0)$ and consider
$0\le\eta\le4$. For sufficiently small $t$,
$\chi(\sqrt{\nu t}\,\eta)=1$ throughout this range.
Continuity at the vertex implies
\[
\sup_{0\le\eta\le4}
|N_\theta(\sqrt{\nu t}\,\eta,t)-N_\theta(0,0)|
=o(1).
\]
Consequently,
\begin{align*}
x(1-x)tN_\theta(x,t)
&=\sqrt\nu\,\eta\,t^{3/2}
(1-\sqrt{\nu t}\,\eta)
\big(N_\theta(0,0)+o(1)\big)\\
&=\sqrt\nu\,\eta\,N_\theta(0,0)t^{3/2}
+o(t^{3/2}),
\end{align*}
uniformly in $0\le\eta\le4$. Subtracting
\eqref{eq:ap-w-principal} from the trained component and using
$\|e_{m+1}(\cdot,t)\|_\infty=O(t^{m+1})$, we obtain
\[
u_\theta-u
=\sqrt\nu\,\eta\,N_\theta(0,0)t^{3/2}
-t^mW_m(\eta)+o(t^{3/2})+O(t^{m+1}),
\]
which is Eq.~\eqref{eq:ordem}.

In particular, for $m\ge2$,
\[
t^{-3/2}(u_\theta-u)(\sqrt{\nu t}\,\eta,t)
\longrightarrow\sqrt\nu\,\eta\,N_\theta(0,0)
\]
uniformly in $[0,4]$. If $N_\theta(0,0)\ne0$,
the error has exact order $t^{3/2}$ in the uniform norm on the
layer and in the spatial root mean square error.
Indeed, by the change of variables $x=\sqrt{\nu t}\,\eta$,
\begin{align*}
&\lim_{t\downarrow0}t^{-3/2}
\left[
\frac1{4\sqrt{\nu t}}
\int_0^{4\sqrt{\nu t}}|u_\theta(x,t)-u(x,t)|^2\,dx
\right]^{1/2}\\
&\hspace{2cm}
=\left[\frac{\nu|N_\theta(0,0)|^2}{4}
\int_0^4\eta^2\,d\eta\right]^{1/2}
=4\sqrt{\frac{\nu}{3}}\,|N_\theta(0,0)|.
\end{align*}
\end{proof}

\subsection{Proof of Proposition~\ref{prop:constr}}

\begin{proof}
Fix $m\ge1$ and write
$\vartheta_\eps(t)=\vartheta(t/\eps)$.
The proposed approximation is
\[
v_\eps=S_m+\vartheta_\eps w_m,\qquad
w_m=u-S_m.
\]

\emph{1. Representation and boundary conditions.}
For $x\in(0,1)$ and $t>0$, define
\[
N_\eps(x,t)
=\frac{\vartheta_\eps(t)w_m(x,t)}{x(1-x)t}.
\]
Since $w_m$ is smooth for $t>0$ and vanishes on both
lateral faces, the division identities used in the
proof of Corollary~\ref{cor:alvo} yield a
smooth extension of the quotient up to $x=0$ and $x=1$.
Moreover, $\vartheta_\eps=0$ on $[0,\eps]$, so
the extension by zero up to $t=0$ belongs to
$C^\infty(\overline{Q_T})$. Hence,
\[
v_\eps=S_m+x(1-x)tN_\eps
\]
has the representation~\eqref{eq:ansatz} and exactly satisfies
the data on the open faces of $Q_T$.

\emph{2. Residual estimate.}
Using $\Lnu(S_m+w_m)=f(u)$, we obtain
\begin{equation}\label{eq:ap-R-eps}
R(v_\eps)
=\vartheta_\eps' w_m
+(\vartheta_\eps-1)\Lnu w_m
+f(u)-f(v_\eps).
\end{equation}
The right-hand side vanishes for $t\ge2\eps$.
Estimates~\eqref{eq:ap-gauss} and~\eqref{eq:ap-w-der}
imply
\[
|w_m(x,t)|\le Ct^me^{-cx^2/(\nu t)},\qquad
|\Lnu w_m(x,t)|\le Ct^{m-1}e^{-cx^2/(\nu t)}.
\]
Increasing $C$, these estimates remain valid
on $0<t\le T$, by regularity of $w_m$ on time intervals
bounded away from zero.

Since $\vartheta_\eps'$ is supported on $[\eps,2\eps]$,
\[
|\vartheta_\eps'(t)w_m(x,t)|
\le\frac{\|\vartheta'\|_\infty}{\eps}
Ct^me^{-cx^2/(\nu t)}
\le Ct^{m-1}e^{-cx^2/(\nu t)}
\]
on this interval. The functions $u$ and $v_\eps$ are
uniformly bounded in $\eps$, since $S_m$, $w_m$
and $\vartheta$ are bounded. Lipschitz continuity
of $f$ on bounded intervals gives
\[
|f(u)-f(v_\eps)|
\le C|1-\vartheta_\eps|\,|w_m|.
\]
Substituting these estimates into~\eqref{eq:ap-R-eps},
we conclude that
\[
|R(v_\eps)(x,t)|
\le Ct^{m-1}e^{-cx^2/(\nu t)}
\mathbf 1_{\{0<t<2\eps\}}.
\]
Therefore,
\begin{align*}
\|R(v_\eps)\|_{L^2(Q_T)}^2
&\le C\int_0^{2\eps}t^{2m-2}
\int_0^1e^{-2cx^2/(\nu t)}\,dx\,dt\\
&\le C\sqrt\nu\int_0^{2\eps}t^{2m-3/2}\,dt\\
&\le C_m\eps^{2m-1/2}.
\end{align*}
Taking the square root, we obtain
\[
\|\Lnu v_\eps-f(v_\eps)\|_{L^2(Q_T)}
\le C_m\eps^{m-1/4},
\]
with $C_m$ depending only on $m,\nu,k,T,\chi$
and $\vartheta$.
\end{proof}

\section{From residual to error}\label{ap:estab}

We prove the stability estimate used in
Section~\ref{sec:taxas}. Let $u$ be the bounded solution
of Eq.~\eqref{eq:rd} and let $v$ be an approximation of class
$C^{2,1}([0,1]\times[\tau,T])$ for every $0<\tau<T$,
with initial trace in $L^2(0,1)$. Suppose that $v\ge-B_0$
in $Q_T$, with $B_0\ge0$, and define
\[
e=v-u,\qquad R=\Lnu v-f(v),\qquad
g_0=e(\cdot,0),\qquad
g_b(t)=\big(e(0,t),e(1,t)\big).
\]
We assume $R\in L^2(Q_T)$,
$g_0\in L^2(0,1)$ and $g_b\in L^2(0,T;\mathbb R^2)$.
With $\kappa=k(1+B_0)$, we shall prove that
\begin{equation}\label{eq:ap-estabilidade}
\|e\|_{L^2(Q_T)}
\le e^{\kappa T}\left(
\sqrt T\,\|g_0\|_{L^2(0,1)}
+T\|R\|_{L^2(Q_T)}
+\|g_b\|_{L^2(0,T;\mathbb R^2)}
\right).
\end{equation}
In particular, the constant is independent of $\nu>0$.

\begin{proof}
\emph{1. Reduction to an inequality for the heat equation.}
The identity
\[
f(v)-f(u)=k(1-u-v)(v-u)
\]
gives
\[
\Lnu e=a e+R,\qquad a=k(1-u-v)\le k(1+B_0)=\kappa,
\]
since $u\ge0$ and $v\ge-B_0$. For $q=e^{-\kappa t}e$, it follows that
\[
\Lnu q=(a-\kappa)q+e^{-\kappa t}R.
\]
We apply Kato's inequality in parabolic form~\cite{brezis1983} by convex regularization. Let
\[
j_\delta(s)=\sqrt{s^2+\delta^2}-\delta,\qquad \delta>0.
\]
We have $j_\delta''\ge0$, $|j_\delta'|\le1$ and
$sj_\delta'(s)\ge0$. Thus,
\begin{align*}
\Lnu j_\delta(q)
&=j_\delta'(q)\big((a-\kappa)q+e^{-\kappa t}R\big)
-\nu j_\delta''(q)|q_x|^2\\
&\le e^{-\kappa t}|R|.
\end{align*}
Letting $\delta\downarrow0$, we obtain, in the sense of
distributions,
\begin{equation}\label{eq:ap-kato}
\Lnu|q|\le e^{-\kappa t}|R|\le |R|.
\end{equation}

\emph{2. Representation of the majorizing solution.}
Let $H_\nu(x,y,t)$ be the Dirichlet heat kernel on
$(0,1)$ and let
\[
(\mathcal H_\nu(t)h)(x)=\int_0^1H_\nu(x,y,t)h(y)\,dy.
\]
For $\xi\in\{0,1\}$, denote by
\[
P_{\nu,\xi}(x,t)
=-\nu\,\partial_{n_y}H_\nu(x,\xi,t)
\]
the Poisson kernel of the face $y=\xi$, where $n_y$ is the
outward normal in the second argument.
The kernels $H_\nu$ and $P_{\nu,\xi}$ are nonnegative.
The representation of the constant solution equal to one gives
\begin{equation}\label{eq:ap-massa}
\int_0^1H_\nu(x,y,t)\,dy
+\sum_{\xi=0,1}\int_0^tP_{\nu,\xi}(x,s)\,ds=1.
\end{equation}
In particular, the combined temporal mass of the lateral
kernels is bounded by one, uniformly in $\nu$.

Fix $\tau>0$. By the comparison principle applied
to $j_\delta(q)$ in $(0,1)\times(\tau,T)$, followed by the
limit $\delta\downarrow0$, for $t>\tau$ we have
\begin{align}
|q(x,t)|
&\le \big(\mathcal H_\nu(t-\tau)|q(\cdot,\tau)|\big)(x)
+\int_\tau^t\big(\mathcal H_\nu(t-s)|R(\cdot,s)|\big)(x)\,ds
\nonumber\\
&\quad+\sum_{\xi=0,1}\int_\tau^t
P_{\nu,\xi}(x,t-s)|g_{b,\xi}(s)|\,ds.
\label{eq:ap-comparacao}
\end{align}
Here we use $e^{-\kappa s}\le1$ and write $g_{b,\xi}$
for the component of the lateral datum on the face $x=\xi$.

Since $q(\cdot,\tau)\to g_0$ in $L^2(0,1)$ as
$\tau\downarrow0$, strong continuity of the semigroup
allows passage to the limit in the first term.
In both integrals, the integrands are nonnegative,
and monotone convergence applies.
Thus, for almost every $(x,t)\in Q_T$,
\begin{equation}\label{eq:ap-majorante}
|q(x,t)|\le A(x,t)+F(x,t)+P(x,t),
\end{equation}
where
\begin{align*}
A(x,t)&=\big(\mathcal H_\nu(t)|g_0|\big)(x),\\
F(x,t)&=\int_0^t\big(\mathcal H_\nu(t-s)|R(\cdot,s)|\big)(x)\,ds,\\
P(x,t)&=\sum_{\xi=0,1}\int_0^t
P_{\nu,\xi}(x,t-s)|g_{b,\xi}(s)|\,ds.
\end{align*}

\emph{3. Estimates uniform in $\nu$.}
The Dirichlet heat semigroup is contractive on
$L^2(0,1)$. Indeed, for smooth data homogeneous
on the boundary, the energy identity yields
\[
\frac12\frac{d}{dt}\|\mathcal H_\nu(t)h\|_2^2
=-\nu\|\partial_x\mathcal H_\nu(t)h\|_2^2\le0,
\]
and the conclusion for $h\in L^2(0,1)$ follows by density.
Therefore,
\begin{equation}\label{eq:ap-A}
\|A\|_{L^2(Q_T)}
\le\sqrt T\,\|g_0\|_{L^2(0,1)}.
\end{equation}
By the same contraction,
\[
\|F(\cdot,t)\|_{L^2(0,1)}
\le\int_0^t\|R(\cdot,s)\|_{L^2(0,1)}\,ds.
\]
Young's inequality for temporal convolution gives
\begin{equation}\label{eq:ap-F}
\|F\|_{L^2(Q_T)}\le T\|R\|_{L^2(Q_T)}.
\end{equation}

For the lateral term, the Cauchy--Schwarz inequality
with respect to the measure defined by the Poisson kernels
and identity~\eqref{eq:ap-massa} give
\[
|P(x,t)|^2
\le\sum_{\xi=0,1}\int_0^t
P_{\nu,\xi}(x,t-s)|g_{b,\xi}(s)|^2\,ds.
\]
Integrating in $x$ and $t$ and applying Tonelli's theorem,
we obtain
\begin{align*}
\|P\|_{L^2(Q_T)}^2
&\le\sum_{\xi=0,1}\int_0^T|g_{b,\xi}(s)|^2
\left(\int_0^1\int_0^{T-s}
P_{\nu,\xi}(x,r)\,dr\,dx\right)ds\\
&\le\sum_{\xi=0,1}\int_0^T|g_{b,\xi}(s)|^2\,ds.
\end{align*}
In the last step we again used~\eqref{eq:ap-massa}
and the fact that the spatial interval has unit length.
Hence,
\begin{equation}\label{eq:ap-P}
\|P\|_{L^2(Q_T)}
\le\|g_b\|_{L^2(0,T;\mathbb R^2)}.
\end{equation}

Combining~\eqref{eq:ap-majorante} with
\eqref{eq:ap-A}, \eqref{eq:ap-F} and~\eqref{eq:ap-P}
and using $|e|\le e^{\kappa T}|q|$, we obtain
\eqref{eq:ap-estabilidade}.
\end{proof}

For the functional~\eqref{eq:J} associated with
Eq.~\eqref{eq:rd}, the errors in the exactly enforced data
vanish and
\[
J(v)=\|R\|_{L^2(Q_T)}^2+
\lambda\left(\|g_0\|_{L^2(0,1)}^2
+\|g_b\|_{L^2(0,T;\mathbb R^2)}^2\right).
\]
Applying the Cauchy--Schwarz inequality
to~\eqref{eq:ap-estabilidade} yields the explicit estimate
\begin{equation}\label{eq:ap-J}
\|v-u\|_{L^2(Q_T)}
\le e^{k(1+B_0)T}
\left(T^2+\frac{T+1}{\lambda}\right)^{1/2}
J(v)^{1/2}.
\end{equation}

\bibliographystyle{ieeetr}
\bibliography{references}

@article{raissi2019,
  author = {M. Raissi and P. Perdikaris and G. E. Karniadakis},
  title = {{Physics-informed neural networks: a deep learning framework for solving forward and inverse problems involving nonlinear partial differential equations}},
  journal = {J. Comput. Phys.},
  volume = {378},
  pages = {686--707},
  year = {2019}
}

@article{shin2020,
  author = {Y. Shin and J. Darbon and G. E. Karniadakis},
  title = {{On the convergence of physics informed neural networks for linear second-order elliptic and parabolic type PDEs}},
  journal = {Commun. Comput. Phys.},
  volume = {28},
  pages = {2042--2074},
  year = {2020},
  doi = {10.4208/cicp.OA-2020-0193},
  note = {\url{https://doi.org/10.4208/cicp.OA-2020-0193}}
}

@article{mishra2023,
  author = {S. Mishra and R. Molinaro},
  title = {{Estimates on the generalization error of physics-informed neural networks for approximating PDEs}},
  journal = {IMA J. Numer. Anal.},
  volume = {43},
  pages = {1--43},
  year = {2023},
  doi = {10.1093/imanum/drab093},
  note = {\url{https://doi.org/10.1093/imanum/drab093}}
}

@article{temam1982,
  author = {R. Temam},
  title = {{Behaviour at time $t=0$ of the solutions of semi-linear evolution equations}},
  journal = {J. Differential Equations},
  volume = {43},
  pages = {73--92},
  year = {1982}
}

@incollection{taylor1962,
  author = {G. I. Taylor},
  title = {{On scraping viscous liquid from a plane surface}},
  booktitle = {Miszellaneen der Angewandten Mechanik (Festschrift Walter Tollmien)},
  publisher = {Akademie-Verlag},
  address = {Berlin},
  pages = {313--315},
  year = {1962}
}

@article{moffatt1964,
  author = {H. K. Moffatt},
  title = {{Viscous and resistive eddies near a sharp corner}},
  journal = {J. Fluid Mech.},
  volume = {18},
  pages = {1--18},
  year = {1964}
}

@book{strang1973,
  author = {G. Strang and G. J. Fix},
  title = {An Analysis of the Finite Element Method},
  publisher = {Prentice-Hall},
  year = {1973}
}

@article{fix1973,
  author = {G. J. Fix and S. Gulati and G. I. Wakoff},
  title = {{On the use of singular functions with finite element approximations}},
  journal = {J. Comput. Phys.},
  volume = {13},
  pages = {209--228},
  year = {1973}
}

@article{flyer2003,
  author = {N. Flyer and B. Fornberg},
  title = {{Accurate numerical resolution of transients in initial-boundary value problems for the heat equation}},
  journal = {J. Comput. Phys.},
  volume = {184},
  pages = {526--539},
  year = {2003}
}

@article{chen2011,
  author = {Q. Chen and Z. Qin and R. Temam},
  title = {{Numerical resolution near $t=0$ of nonlinear evolution equations in the presence of corner singularities in space dimension 1}},
  journal = {Commun. Comput. Phys.},
  volume = {9},
  pages = {568--586},
  year = {2011},
  doi = {10.4208/cicp.110909.160310s},
  note = {\url{https://doi.org/10.4208/cicp.110909.160310s}}
}

@article{boyd1999,
  author = {J. P. Boyd and N. Flyer},
  title = {{Compatibility conditions for time-dependent partial differential equations and the rate of convergence of Chebyshev and Fourier spectral methods}},
  journal = {Comput. Methods Appl. Mech. Engrg.},
  volume = {175},
  pages = {281--309},
  year = {1999}
}

@article{schultz1989,
  author = {W. W. Schultz and N. Y. Lee and J. P. Boyd},
  title = {{Chebyshev pseudospectral method of viscous flows with corner singularities}},
  journal = {J. Sci. Comput.},
  volume = {4},
  pages = {1--24},
  year = {1989}
}

@article{botella1998,
  author = {O. Botella and R. Peyret},
  title = {{Benchmark spectral results on the lid-driven cavity flow}},
  journal = {Computers \& Fluids},
  volume = {27},
  pages = {421--433},
  year = {1998}
}

@article{kondratev1967,
  author = {V. A. Kondrat'ev},
  title = {{Boundary value problems for elliptic equations in domains with conical or angular points}},
  journal = {Trudy Moskov. Mat. Obshch.},
  volume = {16},
  pages = {209--292},
  year = {1967},
  note = {Em russo}
}

@book{kozlov2001,
  author = {V. A. Kozlov and V. G. Maz'ya and J. Rossmann},
  title = {Spectral Problems Associated with Corner Singularities of Solutions to Elliptic Equations},
  series = {Mathematical Surveys and Monographs},
  volume = {85},
  publisher = {American Mathematical Society},
  address = {Providence, RI},
  year = {2001}
}

@article{lagaris1998,
  author = {I. E. Lagaris and A. Likas and D. I. Fotiadis},
  title = {{Artificial neural networks for solving ordinary and partial differential equations}},
  journal = {IEEE Trans. Neural Networks},
  volume = {9},
  pages = {987--1000},
  year = {1998}
}

@article{sukumar2022,
  author = {N. Sukumar and A. Srivastava},
  title = {{Exact imposition of boundary conditions with distance functions in physics-informed deep neural networks}},
  journal = {Comput. Methods Appl. Mech. Engrg.},
  volume = {389},
  pages = {114333},
  year = {2022}
}

@misc{wang2023expert,
  author = {S. Wang and S. Sankaran and H. Wang and P. Perdikaris},
  title = {{An expert's guide to training physics-informed neural networks}},
  howpublished = {arXiv:2308.08468},
  year = {2023}
}

@inproceedings{hao2023pinnacle,
  author = {Z. Hao and J. Yao and C. Su and H. Su and Z. Wang and F. Lu and Z. Xia and Y. Zhang and S. Liu and L. Lu and J. Zhu},
  title = {{PINNacle: a comprehensive benchmark of physics-informed neural networks for solving PDEs}},
  booktitle = {Advances in Neural Information Processing Systems},
  volume = {37},
  year = {2024},
  doi = {10.52202/079017-2442},
  note = {\url{https://doi.org/10.52202/079017-2442}}
}

@misc{sheikholeslami2025,
  author = {M. Sheikholeslami},
  title = {{Physics-informed neural networks with hard and soft boundary conditions for problems in fluid dynamics}},
  howpublished = {Licentiate thesis, Chalmers University of Technology},
  year = {2025}
}

@misc{roohi2026,
  author = {E. Roohi and C. J. McDevitt},
  title = {{Regional accuracy of physics-informed neural networks in deep lid-driven cavities}},
  howpublished = {arXiv:2610.38814v4},
  year = {2026}
}

@article{hu2024sepinn,
  author = {T. Hu and B. Jin and Z. Zhou},
  title = {{Solving Poisson problems in polygonal domains with singularity enriched physics informed neural networks}},
  journal = {SIAM J. Sci. Comput.},
  volume = {46},
  pages = {C369--C398},
  year = {2024},
  doi = {10.1137/23M1601195},
  note = {\url{https://doi.org/10.1137/23M1601195}}
}

@article{hu2023split,
  author = {T. Hu and B. Jin and Z. Zhou},
  title = {{Solving elliptic problems with singular sources using singularity splitting deep Ritz method}},
  journal = {SIAM J. Sci. Comput.},
  volume = {45},
  pages = {A2043--A2074},
  year = {2023},
  doi = {10.1137/22M1520840},
  note = {\url{https://doi.org/10.1137/22M1520840}}
}

@article{gu2022,
  author = {Y. Gu and C. Zhang and P. Zhang and M. V. Golub},
  title = {{Enriched physics-informed neural networks for in-plane crack problems: theory and MATLAB codes}},
  journal = {Int. J. Solids Struct.},
  volume = {276},
  pages = {112321},
  year = {2023},
  doi = {10.1016/j.ijsolstr.2023.112321},
  note = {\url{https://doi.org/10.1016/j.ijsolstr.2023.112321}}
}

@article{gie2023,
  author = {G.-M. Gie and Y. Hong and C.-Y. Jung and D. Lee},
  title = {{Singular layer physics-informed neural network method for convection-dominated boundary layer problems in two dimensions}},
  journal = {J. Comput. Appl. Math.},
  volume = {474},
  pages = {116918},
  year = {2026},
  doi = {10.1016/j.cam.2025.116918},
  note = {\url{https://doi.org/10.1016/j.cam.2025.116918}}
}

@article{arzani2023,
  author = {A. Arzani and K. W. Cassel and R. M. D'Souza},
  title = {{Theory-guided physics-informed neural networks for boundary layer problems with singular perturbation}},
  journal = {J. Comput. Phys.},
  volume = {473},
  pages = {111768},
  year = {2023}
}

@article{abbasi2022,
  author = {J. Abbasi and P. {\O}. Andersen},
  title = {{Physical activation functions (PAFs): an approach for more efficient induction of physics into physics-informed neural networks (PINNs)}},
  journal = {Neurocomputing},
  volume = {608},
  pages = {128352},
  year = {2024},
  doi = {10.1016/j.neucom.2024.128352},
  note = {\url{https://doi.org/10.1016/j.neucom.2024.128352}}
}

@article{moes1999,
  author = {N. Mo\"es and J. Dolbow and T. Belytschko},
  title = {{A finite element method for crack growth without remeshing}},
  journal = {Int. J. Numer. Methods Engrg.},
  volume = {46},
  pages = {131--150},
  year = {1999}
}

@article{gracia2019,
  author = {J. L. Gracia and E. O'Riordan},
  title = {{Parameter-uniform numerical methods for singularly perturbed parabolic problems with incompatible boundary-initial data}},
  journal = {Appl. Numer. Math.},
  volume = {146},
  pages = {436--451},
  year = {2019},
  doi = {10.1016/j.apnum.2019.08.005},
  note = {\url{https://doi.org/10.1016/j.apnum.2019.08.005}}
}

@article{liu2022vpv,
  author = {Y. Liu and C. Yang},
  title = {{VPVnet: a velocity-pressure-vorticity neural network method for the Stokes' equations under reduced regularity}},
  journal = {Commun. Comput. Phys.},
  volume = {31},
  pages = {739--770},
  year = {2022}
}

@misc{giecorner2026,
  author = {G.-M. Gie and Y. Hong and C.-Y. Jung},
  title = {{Singular layer PINN methods for steep reaction-diffusion equations in convex polygonal domains}},
  howpublished = {arXiv:2612.02242},
  note = {Accepted for publication in a proceedings volume of the American Mathematical Society},
  year = {2026}
}

@article{stortkuhl1994,
  author = {T. St\"ortkuhl and C. Zenger and S. Zimmer},
  title = {{An asymptotic solution for the singularity at the angular point of the lid driven cavity}},
  journal = {Int. J. Numer. Methods Heat Fluid Flow},
  volume = {4},
  pages = {47--59},
  year = {1994}
}

@article{brezis1983,
  author = {H. Brezis and A. Friedman},
  title = {{Nonlinear parabolic equations involving measures as initial conditions}},
  journal = {J. Math. Pures Appl.},
  volume = {62},
  pages = {73--97},
  year = {1983}
}

@article{hancock1981,
  author = {C. Hancock and E. Lewis and H. K. Moffatt},
  title = {{Effects of inertia in forced corner flows}},
  journal = {J. Fluid Mech.},
  volume = {112},
  pages = {315--327},
  year = {1981}
}

@book{lieberman1996,
  author = {G. M. Lieberman},
  title = {Second Order Parabolic Differential Equations},
  publisher = {World Scientific},
  address = {Singapore},
  year = {1996}
}

@article{desimon1964,
  author = {L. de Simon},
  title = {{Un'applicazione della teoria degli integrali singolari allo studio delle equazioni differenziali lineari astratte del primo ordine}},
  journal = {Rend. Sem. Mat. Univ. Padova},
  volume = {34},
  pages = {205--223},
  year = {1964}
}

\end{document}